\documentclass[reqno]{amsproc}
\usepackage[T1]{fontenc}
\usepackage{lmodern}
\usepackage{amsmath,amssymb,mathtools}
\usepackage{microtype}
\usepackage{enumitem}
\usepackage[hidelinks]{hyperref}

\newtheorem{theorem}{Theorem}[section]
\newtheorem{proposition}[theorem]{Proposition}
\newtheorem{lemma}[theorem]{Lemma}
\newtheorem{corollary}[theorem]{Corollary}
\theoremstyle{definition}

\theoremstyle{remark}
\newtheorem{remark}[theorem]{Remark}
\newtheorem{example}[theorem]{Example}
\numberwithin{equation}{section}
\newcommand{\N}{\mathbb N}
\newcommand{\Nzero}{\mathbb N_0}
\newcommand{\Z}{\mathbb Z}
\newcommand{\C}{\mathbb C}
\newcommand{\R}{\mathbb R}
\newcommand{\T}{\mathbb T}
\newcommand{\BH}{\mathcal B(H)}

\newcommand{\bS}{\boldsymbol S}
\newcommand{\bT}{\boldsymbol T}
\newcommand{\bA}{\boldsymbol A}
\newcommand{\bB}{\boldsymbol B}

\newcommand{\bW}{\boldsymbol W}
\newcommand{\be}{\boldsymbol 1}
\newcommand{\zero}{\boldsymbol 0}
\newcommand{\norm}[1]{\lVert #1\rVert}
\newcommand{\ip}[2]{\langle #1,#2\rangle}

\DeclareMathOperator{\spancl}{\overline{span}}

\setlist[enumerate,1]{label=\textup{(\roman*)},leftmargin=*,itemsep=2pt,topsep=4pt}
\allowdisplaybreaks[1]

\title[Orbit norms and joint subnormality]{Orbit norms, tensor powers, and joint subnormality}
\author{Mohamed Amine Aouichaoui}
\address{Department of Mathematics, Faculty of Sciences of Monastir,
University of Monastir, 5019 Monastir, Tunisia}
\email{amine.aouichaoui@fsm.rnu.tn}
\author{Jan Stochel}
\thanks{The research of the second author
was supported by the National Science Centre, Poland,
under OPUS grant no.~DEC-2024/55/B/ST1/00280.}
\address{Institute of Mathematics, Jagiellonian University,
ul. prof. Stanis{\l}awa {\L}ojasiewicza 6, 30-348 Krak{\'o}w, Poland}
\email{jan.stochel@uj.edu.pl}
\author{Jerzy Bart{\l}omiej Stochel}
\address{Faculty of Applied Mathematics, AGH University of Krakow,
al. Adama Mickiewicza 30, 30-059 Krak{\'o}w, Poland}
\email{stochel@agh.edu.pl}
\date{}
\hypersetup{pdftitle={Orbit norms, tensor powers, and joint subnormality},
 pdfsubject={Powered moments, joint subnormality, symmetric tensors, unitary rigidity, and quasinormal roots},
 pdfauthor={Mohamed Amine Aouichaoui, Jan Stochel, and Jerzy Bartlomiej Stochel}}

\begin{document}
\begin{abstract}
We study positive definiteness of fixed positive powers of squared orbit
norms of bounded operators. For commuting tuples whose product is nonzero,
the condition forces joint subnormality for every positive real exponent;
for positive integral exponents it is equivalent to joint subnormality.
Without a restriction on the product, the exponents that force joint
subnormality for all commuting tuples of length at least two are exactly
those in $(0,1]$. For a real exponent $p\in(0,1)$, norms of monomials are
multiplicative on common invariant subspaces and their kernels are
linearly ordered. Explicit weighted-shift tuples give sharp thresholds
for powered moments and tensor powers. We obtain symmetric tensor-power
criteria and characterize entire-function tests with nonnegative
coefficients on contractions. For polynomials with nonnegative
coefficients, a positive linear coefficient characterizes universal
tests on arbitrary bounded commuting tuples of length at least two.
Using Jain's rank-two matrix criterion, we prove that, for
$p\in(0,\infty)\setminus\N$, an invertible operator is a scalar multiple
of a unitary precisely when its powered orbit Hankel matrix of order
$\lfloor p\rfloor+3$ is positive semidefinite for every vector. This
order is optimal, even in dimension two. Using Brown's representation
and quasinormal similarity theory, we determine which quasinormal
operators admit bounded or quasinormal roots. As an application, we
exhibit a pure quasinormal operator with bounded roots of
every order at least two but no quasinormal roots of these orders,
answering a question of
Pietrzycki and Stochel. For roots of quasinormal operators, the
powered-orbit condition is characterized by quasinormality and a
spectral restriction when the exponent is nonintegral.
\end{abstract}
\maketitle
\enlargethispage{2pt}

\section{Introduction and main results}

Squared orbit norms characterize subnormality through their moment
structure. The question considered here is how much of that information
survives after applying a fixed positive power, an entire function, or a
tensor-power construction. These operations are closely related, but
the answers differ sharply between one operator and several commuting
operators, and between integral and nonintegral exponents.

In \cite[p.~237]{Sto91}, Stochel asked whether a bounded operator $S$
is subnormal whenever $(\norm{S^nf}^{2j})_{n\geq0}$ is positive definite
for a fixed integer $j\geq2$ and every $f\in H$. The algebraic case was
settled in \cite[Proposition~6.2]{Sto91}. We prove the unrestricted
one-operator implication for every real exponent $p\in(0,\infty)$ using almost
norm-attaining vectors, and establish the multivariable counterpart when
the product of the components is nonzero. For arbitrary commuting tuples,
the exact universal range is $p\in(0,1]$. The obstruction for $p\in(1,\infty)$ is
exhibited by a single family of jointly cyclic, individually subnormal
weighted-shift tuples with zero pairwise products, obtained by weighting
and extending Lubin's two-arm example \cite[Section~2]{Lub78}.

The proofs use the classical squared-orbit criterion of
Embry--Lambert--Lubin, in the unrestricted bounded form recorded in
\cite[p.~169, (2.2)]{BS07}. Lambert's original formulation in
\cite[p.~478]{Lam76} assumes injectivity; the one-operator version used
here is stated in \cite[Theorem~2.1, (LL)]{Sto91}. Lubin's
\cite[Theorem~3.2]{Lub79} supplies the corresponding multivariable moment
framework. The simultaneous approximate eigenvectors needed in the
multivariable argument follow from the joint approximate-point spectral
mapping theorem of Choi and Davis \cite[Theorem~1]{CD74}; the main
remaining step is to recover ordinary orbit positivity from its powered
form.

We use $\N=\{1,2,\ldots\}$ and $\Nzero=\{0,1,2,\ldots\}$.
Throughout, $H$ is a nonzero complex Hilbert space, not necessarily
separable, and the tuple length $\kappa$ belongs to $\N$.
Scalar power exponents are real unless explicitly restricted to integers.
We write $\BH$ for the algebra of bounded linear operators on $H$.
Inner products are linear in the first variable. For a commuting tuple
$\bS=(S_1,\ldots,S_\kappa)\in\BH^\kappa$ and
$\alpha=(\alpha_1,\ldots,\alpha_\kappa)\in\Nzero^\kappa$, write
$\bS^\alpha=S_1^{\alpha_1}\cdots S_\kappa^{\alpha_\kappa}$ and
$\be=(1,\ldots,1)$. A real function $a$ on $\Nzero^\kappa$ is
\emph{positive definite} if
\begin{equation}\label{eq:pd}
 \sum_{r,s=1}^m a(\alpha_r+\alpha_s)c_r\overline{c_s}\geq0
 \quad
 (m\in\N,\ \alpha_r\in\Nzero^\kappa,\ c_r\in\C).
\end{equation}
Thus the involution on $\Nzero^\kappa$ is the identity. It is
\emph{conditionally positive definite} if \eqref{eq:pd} is required only
when $\sum_r c_r=0$. For a real exponent $p\in(0,\infty)$, put
\begin{equation}\label{eq:power-condition}
 (\mathrm P_p)\qquad
 \alpha\longmapsto\norm{\bS^\alpha f}^{2p}
 \text{ is positive definite for every }f\in H.
\end{equation}
We set $\bS^{\zero}=I$ and use the convention $0^0=1$ in moment formulas.
The tuple is \emph{jointly subnormal} if it has a commuting bounded normal
extension on a Hilbert space containing $H$.

For $j\in\N$, let $H^{\otimes j}$ denote the $j$-fold Hilbert
tensor product of $H$, and let $H^{\odot j}$ be its closed subspace
fixed by all permutations of the factors. For $A\in\BH$, put
$A^{\odot j}=A^{\otimes j}|_{H^{\odot j}}$.
Tensor powers of tuples are taken componentwise.

\begin{theorem}\label{thm:main}
Let $\kappa\in\N$, let $\bS\in\BH^\kappa$ be commuting, and suppose that
\begin{equation}\label{eq:nonzero}
 S_1\cdots S_\kappa\ne0.
\end{equation}
For every real exponent $p\in(0,\infty)$, condition \textup{$(\mathrm P_p)$} implies that
$\bS$ is jointly subnormal. In particular, for every $j\in\N$, the
following conditions are equivalent:
\begin{enumerate}
\item\label{main:subnormal} $\bS$ is jointly subnormal;
\item\label{main:pd} $\bS$ satisfies \textup{$(\mathrm P_j)$};
\item\label{main:moment} for every $f\in H$, there is a finite positive
Borel measure $\nu_f$ on $[0,\infty)^\kappa$ such that
\[
 \norm{\bS^\alpha f}^{2j}=\int t^\alpha\,d\nu_f(t)
 \qquad(\alpha\in\Nzero^\kappa).
\]
\item\label{main:full-tensor}
$(S_1^{\otimes j},\ldots,S_\kappa^{\otimes j})$
is jointly subnormal;
\item\label{main:symmetric-tensor}
$(S_1^{\odot j},\ldots,S_\kappa^{\odot j})$
is jointly subnormal.
\end{enumerate}
Every representing measure in \textup{\ref{main:moment}} is supported in
$\prod_{i=1}^\kappa[0,\norm{S_i}^{2j}]$ and is unique.
\end{theorem}

The positive-power implication and the equivalence
\textup{(i)}$\Leftrightarrow$\textup{(ii)}$\Leftrightarrow$\textup{(iii)}
are proved in Section~\ref{sec:nonzero}; the tensor-power equivalences
\textup{(i)}$\Leftrightarrow$\textup{(iv)}$\Leftrightarrow$\textup{(v)}
are proved in Section~\ref{sec:tensor-applications}.

Condition \eqref{eq:nonzero} means only that the product is not the zero
operator; injectivity, dense range, and invertibility of that product
are not assumed. In particular, the theorem applies to commuting tuples
of injective operators on a nonzero Hilbert space. For $\kappa=1$, the
excluded zero operator is itself subnormal and satisfies every
$(\mathrm P_p)$ and both tensor-power criteria.

The product hypothesis can be removed throughout the range $p\in(0,1]$.
The following theorem gives the complete answer for arbitrary commuting
tuples; its proof appears in Section~\ref{sec:small-powers}.

\begin{theorem}\label{thm:universal-range}
Fix $\kappa\in\N$ with $\kappa\geq2$. The real exponents $p\in(0,\infty)$ for which
\textup{$(\mathrm P_p)$} implies joint subnormality for every commuting
bounded $\kappa$-tuple on every complex Hilbert space are exactly those in $(0,1]$.
If $p\in(0,1)$ and a commuting tuple $\bS\in\BH^\kappa$
satisfies \textup{$(\mathrm P_p)$}, then, for
all $\alpha,\beta\in\Nzero^\kappa$ and every closed subspace $M$
invariant under both $\bS^\alpha$ and $\bS^\beta$,
\[
 \norm{\bS^{\alpha+\beta}|_M}
 =\norm{\bS^\alpha|_M}\,\norm{\bS^\beta|_M}.
\]
Moreover, $\ker\bS^{\alpha+\beta}$ equals either
$\ker\bS^\alpha$ or $\ker\bS^\beta$; in particular, the kernels of
all monomials are linearly ordered by inclusion.
\end{theorem}

The following construction gives the obstruction for $p\in(1,\infty)$,
including for the tensor-power criteria.

\begin{theorem}\label{thm:counter-intro}
For every $\kappa\in\N$ with $\kappa\geq2$, there are a complex Hilbert space
$H$ and a jointly cyclic commuting tuple
$\bW=(W_1,\ldots,W_\kappa)\in\BH^\kappa$ such that:
\begin{enumerate}
\item every $W_i$ is a subnormal contraction of norm one, and
$W_iW_l=0$ for distinct $i,l\in\{1,\ldots,\kappa\}$;
\item $\bW$ is not jointly subnormal;
\item for every real exponent $p\in[2,\infty)$ and every $f\in H$, the function
$\alpha\mapsto\norm{\bW^\alpha f}^{2p}$ has a positive representing
measure supported on $\{\zero,e_1,\ldots,e_\kappa\}$;
\item for every $j\in\N$ with $j\geq2$, both
$(W_1^{\otimes j},\ldots,W_\kappa^{\otimes j})$ and
$(W_1^{\odot j},\ldots,W_\kappa^{\odot j})$ are jointly subnormal.
\end{enumerate}
Here $e_i$ denotes the $i$th coordinate vector in $\R^\kappa$.
For each prescribed real exponent $p\in(1,\infty)$, a tuple with the first two properties
can also be chosen to satisfy \textup{$(\mathrm P_p)$}.
\end{theorem}

The construction and proof are given in Section~\ref{sec:fork}.
Thus powered scalar moments of exponent greater than one and
subnormality of symmetric tensor powers do not give unrestricted
joint-subnormality criteria. In contrast,
Theorem~\ref{thm:main} yields both criteria under \eqref{eq:nonzero}.

The following results and applications concern entire-function transforms,
a reformulation of Halmos positivity, finite Hankel tests, and operator
roots. We distinguish the classical ingredients from the extensions
proved here and indicate where the proofs appear.

For entire functions with nonnegative coefficients and a positive linear
coefficient, the positive-definite test on commuting contractions is
already \cite[Theorem~5.1]{Sto91}. The next theorem identifies the
necessity of that coefficient for a universal multivariable test and
gives the conditional-positive and unrestricted polynomial versions.

\begin{theorem}
\label{thm:intro-entire}
Fix $\kappa\in\N$ with $\kappa\geq2$, and let
$\varphi(z)=\sum_{n=0}^{\infty}a_nz^n$ be a nonconstant entire
function, where $a_n\in[0,\infty)$ for every $n\in\Nzero$.
The following assertions are equivalent:
\begin{enumerate}
\item $a_1>0$;
\item for every commuting $\kappa$-tuple $\bT$ of contractions on
every nonzero complex Hilbert space $H$, joint subnormality of
$\bT$ is equivalent to positive definiteness, for every $f\in H$,
of the function
\[
 \Nzero^\kappa\ni\alpha
 \longmapsto\varphi(\|\bT^\alpha f\|^2);
\]
\item the universal equivalence in \textup{(ii)} holds with
conditional positive definiteness in place of positive definiteness.
\end{enumerate}
If $\varphi$ is a polynomial or $\varphi(0)=0$, assertions
\textup{(i)} and \textup{(ii)} remain equivalent when
\textup{(ii)} quantifies over arbitrary commuting bounded
$\kappa$-tuples, without requiring contractivity.
For polynomial $\varphi$, the universal equivalence in
\textup{(ii)}, in either the contraction or the unrestricted
bounded-tuple formulation, may equivalently be stated with the
requirement that, for every $f\in H$, there exists a finite positive
Borel measure $\mu_f$ on $[0,\infty)^\kappa$ satisfying
\[
 \varphi(\|\bT^\alpha f\|^2)
 =\int_{[0,\infty)^\kappa}t^\alpha\,d\mu_f(t)
 \qquad(\alpha\in\Nzero^\kappa).
\]
\end{theorem}

The proof is given in Section~\ref{sec:entire}.
For commuting contractions with nonzero component product,
Corollary~\ref{cor:entire-nonzero} removes the requirement $a_1>0$;
its positive-definiteness formulation also applies to arbitrary
bounded tuples when $\varphi$ is a polynomial or $\varphi(0)=0$.
For one operator, the nonzero-product restriction can be omitted as well.
The scalar entire-function conclusion answers the question posed by
Jab{\l}o{\'n}ski, Jung, and Stochel in \cite[Problem~1.1.2]{JJS22}.
It extends the earlier algebraic case in \cite[Theorem~6.3]{Sto91}.
Here the additional input is recovery of subnormality from the first
nonzero higher Taylor term, using Theorem~\ref{thm:main}.

Section~\ref{sec:tensor-applications} also treats the one-operator
case of the tensor-power equivalences in Theorem~\ref{thm:main}.
For one operator, the nonzero-product assumption is unnecessary.
The full-tensor criterion follows from Magajna \cite[Theorem~1]{Mag85}
and Stochel \cite[Theorem~2.4(ii)]{Sto96}; the symmetric criterion
addresses the question in \cite[p.~139]{Sto96}.
Proposition~\ref{prop:mixed-recovery} gives a recovery argument using
mixed symmetric tensors and peripheral approximate eigenvectors, followed
by an application to the composition operators in \cite{SS17}.
The public candidate manuscript \cite{MDW26} states the scalar symmetric
criterion and this composition application, and uses the same mixed-tensor
identity. Its archive labels the submission as unverified. We acknowledge
this overlap and give proofs in the present framework, without claiming priority
for the scalar symmetric-power assertion.

Scalar orbit-norm tests do not force commutativity: noncommuting
unitaries satisfy every positive-power test. For comparison, the next
proposition records a powered reformulation of the bounded Halmos
criterion \cite[Theorem~3.2]{Sto98}, which also forces commutativity. For an arbitrary tuple
$\bS=(S_1,\ldots,S_\kappa)\in\BH^\kappa$, interpret
$\bS^\alpha=S_1^{\alpha_1}\cdots S_\kappa^{\alpha_\kappa}$
in the indicated order. Put $\Omega=\Nzero^\kappa\times H$ and define
\[
 K_{\bS}\bigl((\alpha,f),(\beta,g)\bigr)
 =\ip{\bS^\beta f}{\bS^\alpha g}.
\]
A scalar kernel $L$ on $\Omega$ is positive definite if
$[L(z_r,z_s)]_{r,s=1}^{m}$ is positive semidefinite for every
$m\in\N$ and every $z_1,\ldots,z_m\in\Omega$.

\begin{proposition}
\label{thm:intro-Halmos}
Let $\kappa,j\in\N$, and let $\bS\in\BH^\kappa$ be arbitrary.
The following conditions are equivalent:
\begin{enumerate}
\item $\bS$ is jointly subnormal;
\item for every finitely supported family
$(f_\alpha)_{\alpha\in\Nzero^\kappa}$ in $H$,
\[
 \sum_{\alpha,\beta\in\Nzero^\kappa}
 \ip{\bS^\alpha f_\beta}{\bS^\beta f_\alpha}\geq0;
\]
\item the pointwise power $(1+K_{\bS})^j$ is a positive definite
kernel on $\Omega$.
\end{enumerate}
In particular, condition \textup{(iii)} forces the components of
$\bS$ to commute.
\end{proposition}

The equivalence between \textup{(i)} and \textup{(ii)} is the
bounded Halmos criterion; see \cite[Theorem~3.2]{Sto98} and, for
one operator, \cite[Theorem~2.1]{Sto91}.
Section~\ref{sec:halmos} proves the powered reformulation and shows
why the stabilizing constant cannot generally be omitted.

For nonintegral exponents, a finite Hankel test forces an invertible
operator to be a scalar multiple of a unitary. Its sharp matrix size
comes from Jain's rank-two criterion \cite[Theorem~1.1]{Jai17}; compare
the general Hankel positivity-preserver theorem
\cite[Proposition~4.11]{BGKP22}.
\begin{theorem}\label{intro:finite-hankel}
Let $H$ be a nonzero complex Hilbert space, let $T\in\BH$ be invertible,
and let $p\in(0,\infty)\setminus\N$. Put $m=\lfloor p\rfloor+3\in\N$.
The following conditions are equivalent:
\begin{enumerate}
\item $T=\norm T\,U$ for a unitary operator $U$;
\item $(\norm{T^nh}^{2p})_{n\in\Nzero}$ is positive definite for every
$h\in H$;
\item $\bigl[\norm{T^{r+s}h}^{2p}\bigr]_{r,s=0}^{m-1}\geq0$
for every $h\in H$.
\end{enumerate}
The order $m$ is optimal, even for operators on $\C^2$.
\end{theorem}
The proof, including the optimality assertion, appears in
Section~\ref{sec:unitary-rigidity}.

Brown's representation \cite[Theorem~1]{Brown53} writes every bounded
quasinormal operator, up to unitary equivalence, as
$Q=N\oplus(S\otimes A)$, where $N$ is normal, $S$ is the unilateral
shift, and $A$ is a bounded positive injective operator. Either summand
may be absent. The following classification distinguishes bounded roots
from quasinormal roots.

\begin{theorem}\label{thm:intro-roots}
Let $Q\in\BH$ be quasinormal, let $A$ be its positive weight in
Brown's representation, and let $n\geq2$ be an integer.
\begin{enumerate}
\item $Q$ has a bounded $n$th root if and only if $n$ divides $\dim\ker(A-tI)$
for every $t\in(0,\infty)$ for which this dimension is finite and
positive. Whenever such a root exists, one can choose a root similar
to a quasinormal operator.
\item $Q$ has a quasinormal $n$th root if and only if $A$ is unitarily
equivalent to an orthogonal sum of $n$ copies of a bounded positive
injective operator.
\end{enumerate}
Both conditions are vacuous when $Q$ is normal. No separability
assumption is required.
\end{theorem}

The proof is given in Section~\ref{root:sec}. Part~\textup{(ii)} is a
consequence of Brown's model and the decomposition of a power of the
unilateral shift. In the separable case, sufficiency in part~\textup{(i)}
follows from the similarity theorem of Chen, Herrero, and Wu
\cite[Theorem~2.1]{CHW92}. Necessity follows by applying additivity
of the Fredholm index \cite[Chapter~XI, Theorem~3.7]{Con90}
on spectral quotients. The passage to arbitrary dimension uses uniform
similarity bounds on separable cyclic summands.
In particular, let $M_t$ be multiplication by $t$ on $L^2([1,2],dt)$.
Then $S\otimes M_t$
has bounded roots of every integer order at least two but no
quasinormal roots of those orders (Corollary~\ref{root:example}).
This application of the similarity theorem answers
\cite[Problem~6.4]{PS23} negatively; the earlier distinction
between bounded and subnormal roots was studied by Wogen \cite{Wog85}.
Corollary~\ref{root:orbits} combines the orbit criteria proved here with
the subnormal-root theorem of Pietrzycki and Stochel
\cite[Theorem~1.2]{PS21}. For $p\in(0,\infty)$, a root of a quasinormal
operator passes the powered-orbit test if and only if the root is
quasinormal and either $p\in\N$ or the modulus of its quasinormal power
has at most one strictly positive spectral point.

Related rigidity results for ordinary operator powers were obtained by
Jab{\l}o{\'n}ski, Jung, Pietrzycki, and Stochel
\cite[Theorem~1.2]{JJPS26}: if the squared orbit-norm sequence of $T$
is conditionally positive definite for all vectors and $T^n$ is subnormal
or quasinormal for an integer $n\geq2$, then $T$ has the corresponding
property. The conditional-positivity assumption is essential to the
scope of that result; the existence questions above impose no such
assumption on a candidate root.

Section~\ref{sec:prelim} collects the positivity tools used in the proofs.
Finally, Section~\ref{sec:limitations} gives explicit counterexamples
showing that nonintegral powers need not preserve orbit positivity
and that testing only the vectors of an orthonormal basis is insufficient.

\section{Positivity tools and the scalar base case}\label{sec:prelim}

For general background on subnormal operators we refer to \cite{Con91}.
We use the Embry--Lambert--Lubin criterion in the following form:
\begin{equation}\label{eq:LL}
 \bS\text{ is jointly subnormal}
 \quad\Longleftrightarrow\quad
 \alpha\longmapsto\norm{\bS^\alpha f}^2
 \text{ is positive definite for every }f\in H,
\end{equation}
provided $\kappa\in\N$ and $\bS\in\BH^\kappa$ is a commuting tuple. See
\cite[p.~169, (2.2)]{BS07}; see also \cite{Lam76,Lub79} and
\cite[Theorem~2.1]{Sto91}. For $\kappa\geq2$, positive definiteness alone does not in general
ensure a multivariate moment representation. The representing measures
used below are obtained from joint subnormality or constructed explicitly.

A \emph{Stieltjes moment sequence} is a real sequence
$(a_n)_{n\in\Nzero}$ of the form
$a_n=\int_{[0,\infty)}t^n\,d\mu(t)$ for every $n\in\Nzero$, where
$\mu$ is a finite positive Borel measure with all moments finite.
By the Stieltjes criterion, a real sequence $(a_n)_{n\in\Nzero}$
has such a representation if and only if both $(a_n)_{n\in\Nzero}$ and
$(a_{n+1})_{n\in\Nzero}$ are positive definite; see \cite{ST43}.
Stieltjes moment sequences are closed under pointwise limits and
under multiplication by $c^n$ for any $c\in(0,\infty)$; see
\cite[p.~136, (S2)]{Sto96} and \cite{ST43,BCR84}.
We will also use closure of positive definite functions under pointwise
limits, nonnegative linear combinations, and pointwise products.
The last assertion is the Schur product theorem.

An operator $T$ is \emph{hyponormal} if $T^*T\geq TT^*$ and
\emph{paranormal} if $\norm{Tx}^2\leq\norm{x}\norm{T^2x}$ for all $x$.
Subnormal operators are hyponormal, and hyponormal operators are
paranormal; see \cite{Con91}. The following elementary observation
will also be used independently of any powered-moment hypothesis.

\begin{lemma}\label{lem:paranormal-norming}
Let $T\in\BH$ be paranormal with $\norm T=1$.
If $(u_l)_{l\in\N}$ is a sequence of unit vectors in $H$ such that
$\norm{Tu_l}\to1$, then, for every $n\in\Nzero$,
\[
 \norm{T^nu_l}\longrightarrow1,
 \qquad
 (I-T^{*n}T^n)u_l\longrightarrow0.
\]
\end{lemma}

\begin{proof}
Put $b_{n,l}=\norm{T^nu_l}\leq1$. Paranormality gives
$b_{n,l}^2\leq b_{n-1,l}b_{n+1,l}\leq b_{n+1,l}$ for $n\geq1$.
Since $b_{1,l}\to1$, induction on $n$ proves $b_{n,l}\to1$.
For fixed $n$, the positive contraction $D_n=I-T^{*n}T^n$ satisfies
\[
 \norm{D_nu_l}^2\leq\ip{D_nu_l}{u_l}
 =1-b_{n,l}^2\longrightarrow0.
\]
\end{proof}

\begin{lemma}\label{lem:linearization-general}
Let $\kappa\in\N$, let $a:\Nzero^\kappa\to[0,\infty)$, and let
$p\in(0,\infty)$. If $(a+c)^p$ is positive definite for every
$c\in(0,\infty)$, then $a$ is
conditionally positive definite.
\end{lemma}

\begin{proof}
For every $t>0$, the function
\[
 \frac{(t+a)^p-t^p}{p t^{p-1}}
\]
is conditionally positive definite: the constant term vanishes on
coefficient families of sum zero. As $t\to\infty$, these functions
converge pointwise to $a$. Passing to the limit in each finite
quadratic form proves the assertion.
\end{proof}

\begin{lemma}\label{lem:translation}
Let $\kappa\in\N$ and $\bT\in\BH^\kappa$, with monomials written in fixed
coordinate order. Suppose that there is a sequence of unit vectors
$(u_n)_{n\in\N}$ in $H$ such that, for every $\alpha\in\Nzero^\kappa$,
\begin{equation}\label{eq:norming-vectors}
 \norm{\bT^\alpha u_n}^2\longrightarrow1,
 \qquad
 \bigl((\bT^\alpha)^*\bT^\alpha-I\bigr)u_n\longrightarrow0.
\end{equation}
Let $F:[0,\infty)\to\R$ be continuous. If
$\alpha\mapsto F(\norm{\bT^\alpha h}^2)$ is positive definite for every
$h\in H$, then
$\alpha\mapsto F(\norm{\bT^\alpha f}^2+c)$ is positive definite for
all $f\in H$ and $c\in[0,\infty)$.
In particular, if $\bT$ satisfies \textup{$(\mathrm P_p)$} for some
$p\in(0,\infty)$, then the function
\[
 \alpha\longmapsto(\norm{\bT^\alpha f}^2+c)^p
\]
is positive definite for every $f\in H$ and $c\in[0,\infty)$.
Under this latter hypothesis, $\alpha\mapsto\norm{\bT^\alpha f}^2$ is conditionally
positive definite for every $f\in H$.
\end{lemma}

\begin{proof}
Fix $f\in H$ and $c\geq0$. Multiplying each $u_n$ by a suitable
unimodular scalar, we may assume that
$\operatorname{Re}\langle f,u_n\rangle=0$ without affecting
\eqref{eq:norming-vectors}. For each fixed $\alpha$, set $R=\bT^\alpha$.
Then
\[
 \begin{split}
 \|R(f+\sqrt c\,u_n)\|^2
 &=\|Rf\|^2+c\|Ru_n\|^2
   +2\sqrt c\,\operatorname{Re}\langle f,(R^*R-I)u_n\rangle\\
 &\longrightarrow\|Rf\|^2+c.
 \end{split}
\]
Continuity of $F$ and closure under pointwise limits therefore give
positive definiteness of $\alpha\mapsto F(\|\bT^\alpha f\|^2+c)$.
Taking $F(t)=t^p$ and applying Lemma~\ref{lem:linearization-general}
proves the remaining assertions. Neither commutativity nor a uniform
bound in $\alpha$ is required.
\end{proof}

In particular, if $T$ is paranormal with $\norm T=1$, then
Lemma~\ref{lem:paranormal-norming} supplies the vectors required in
Lemma~\ref{lem:translation}. Thus the constant-addition assertion for
an arbitrary continuous $F$ holds for every such $T$.

\begin{lemma}\label{lem:asymptotic}
Let $\kappa\in\N$, and suppose that
$a:\Nzero^\kappa\to\R$ is conditionally positive definite.
Let $v\in\Nzero^\kappa\setminus\{\zero\}$. Suppose that the sequence
$(a(\alpha+nv))_{n\in\Nzero}$ converges to a finite number $b(\alpha)$
for every $\alpha\in\Nzero^\kappa$. Then $a-b$ is positive definite. In particular,
if $b$ is positive definite, so is $a$.
Moreover, every nonnegative, coordinatewise nonincreasing conditionally
positive definite function on $\Nzero^\kappa$ is positive definite.
\end{lemma}

\begin{proof}
For arbitrary finite families of indices $\alpha_r$ and scalars $c_r$,
apply conditional positivity to
$\sum_r c_r(\delta_{\alpha_r}-\delta_{\alpha_r+nv})$, combining any
coincident indices. Its total coefficient sum is zero, so
\[
 \sum_{r,s}c_r\overline{c_s}\bigl[
 a(\alpha_r+\alpha_s)-2a(\alpha_r+\alpha_s+nv)
 +a(\alpha_r+\alpha_s+2nv)\bigr]\geq0.
\]
Letting $n\to\infty$ proves positivity of $a-b$, and hence of $a$
whenever $b$ is positive definite.

If $a\geq0$ is coordinatewise nonincreasing, then
$a(\alpha+n\be)\downarrow\ell:=\inf_\beta a(\beta)\geq0$ for every
$\alpha$: each fixed $\beta$ is bounded above coordinatewise by
$\alpha+n\be$ for all sufficiently large $n$.
Apply the first assertion with $v=\be$ and the positive definite
constant function $b=\ell$.
\end{proof}

For $\kappa=1$, the lemma says in particular that a conditionally
positive definite sequence converging to a nonnegative number is
positive definite. The limiting zero-sum argument is already
multivariable in \cite[Lemma~4.2 and Theorem~4.1]{Sto91}; the formulation
above also allows a nonconstant limiting function $b$.

The same tools give the scalar base case of the main theorem.

\begin{proposition}\label{prop:single}
Let $S\in\BH$ and $p\in(0,\infty)$. If
$(\norm{S^nf}^{2p})_{n\in\Nzero}$ is positive definite for every
$f\in H$, then $S$ is subnormal. For $p\in\N$, the
converse holds.
\end{proposition}

\begin{proof}
The case $S=0$ is immediate. Otherwise put $T=S/\norm S$.
Multiplication by a positive exponential preserves positive definiteness,
so the hypothesis holds for $T$. Its Hankel minor with indices $0,1$
gives
\[
 \norm{Th}^{4p}\leq\norm h^{2p}\norm{T^2h}^{2p},
 \qquad\text{hence}\qquad
 \norm{Th}^2\leq\norm h\,\norm{T^2h}.
\]
Thus $T$ is paranormal. Lemmas~\ref{lem:paranormal-norming}
and~\ref{lem:translation} make every squared orbit sequence of $T$
conditionally positive definite. These sequences are nonnegative and
decreasing, so Lemma~\ref{lem:asymptotic} and \eqref{eq:LL} give
subnormality of $T$, hence of $S$.
For integral $p$, the converse is the Schur product theorem.
\end{proof}

For the integral-power moment statements, let $\bS\in\BH^\kappa$
be jointly subnormal and choose a commuting bounded normal extension
with joint spectral measure $E$. Push $\langle E(\cdot)f,f\rangle$
forward under $z\mapsto(|z_1|^2,\ldots,|z_\kappa|^2)$ to obtain
$\mu_f$. The spectral theorem gives
\[
 \int_{[0,\infty)^\kappa}t^\alpha\,d\mu_f(t)
 =\norm{\bS^\alpha f}^2\qquad(\alpha\in\Nzero^\kappa).
\]
The usual multiplicative convolution
\cite[Section~2.3 and Theorem~5.2]{DLD25} yields the higher powers.
For $j\in\N$, define
\begin{equation}\label{eq:product-measure}
 M_j(t^{(1)},\ldots,t^{(j)})
 =\bigl(\textstyle\prod_{r=1}^j t^{(r)}_1,
             \ldots,\prod_{r=1}^j t^{(r)}_\kappa\bigr),
 \qquad t^{(r)}\in[0,\infty)^\kappa.
\end{equation}
Then $\nu_{f,j}=(M_j)_*(\mu_f^{\otimes j})$ is a finite positive
measure and, by Tonelli's theorem,
\[
 \int t^\alpha\,d\nu_{f,j}(t)
 =\prod_{r=1}^j\int (t^{(r)})^\alpha\,d\mu_f(t^{(r)})
 =\norm{\bS^\alpha f}^{2j}.
\]
In particular, $\nu_{f,j}$ has mass $\norm f^{2j}$ and
$\mu_f=\nu_{f,1}$ has mass $\norm f^2$.

Every positive measure $\nu$ with these moments has the asserted compact
support, independently of the normal extension chosen. Indeed, for
$q_i=\norm{S_i}^{2j}$, every $R>q_i$ and $n\in\N$ satisfy
\[
 \nu\{t:t_i\geq R\}\leq R^{-n}\int t_i^n\,d\nu(t)
 \leq\norm f^{2j}(q_i/R)^n\longrightarrow0.
\]
Thus $\nu$ is supported in $Q_j=\prod_i[0,\norm{S_i}^{2j}]$,
also when some $q_i=0$. Uniqueness follows from equality of the
polynomial moments and the Stone--Weierstrass theorem on $Q_j$.

\section{The nonzero-product theorem}\label{sec:nonzero}

The following consequence of joint approximate point spectral mapping
\cite[Theorem~1]{CD74} supplies simultaneous approximate eigenvectors compatible with a
peripheral spectral value of the product. The coordinate operators
themselves need not be contractions after normalization.

\begin{lemma}\label{lem:character}
Let $\kappa\in\N$ and let $S_1,\ldots,S_\kappa$ be commuting hyponormal operators. Suppose
that $P=S_1\cdots S_\kappa\ne0$ is normaloid, that is,
$r(P)=\norm P$. Then there exist nonzero complex numbers
$\lambda_1,\ldots,\lambda_\kappa$ and a sequence $(u_n)_{n\in\N}$ of unit vectors such that
\begin{equation}\label{eq:character}
 \left|\prod_i\lambda_i\right|=\norm P,
 \qquad
 (S_i-\lambda_i I)u_n\to0,
 \qquad
 (S_i^*-\overline{\lambda_i}I)u_n\to0
 \quad(1\leq i\leq\kappa).
\end{equation}
Consequently, $T_i=\lambda_i^{-1}S_i$ satisfy
\eqref{eq:norming-vectors}, while $T_1\cdots T_\kappa$ is a
contraction of norm one.
\end{lemma}

\begin{proof}
Normaloidness gives $\mu\in\partial\sigma(P)$ with $|\mu|=\norm P>0$.
The boundary-spectrum theorem gives $\mu\in\sigma_{\mathrm{ap}}(P)$;
see \cite[Chapter~VII, Proposition~6.7]{Con90}. Applying
\cite[Theorem~1]{CD74} to the polynomial
$f(z_1,\ldots,z_\kappa)=z_1\cdots z_\kappa$ gives
$\lambda=(\lambda_1,\ldots,\lambda_\kappa)$ in the joint approximate
point spectrum of $\bS$ with $\prod_i\lambda_i=\mu$.
Thus every $\lambda_i$ is nonzero, and there are unit vectors $u_n$ such
that $(S_i-\lambda_iI)u_n\to0$ for all $i$. Since translation preserves
hyponormality,
\[
 \norm{(S_i^*-\overline{\lambda_i}I)u_n}
 \leq\norm{(S_i-\lambda_iI)u_n}\longrightarrow0.
\]
This proves \eqref{eq:character}.

Put $T_i=\lambda_i^{-1}S_i$. Both $(T_i-I)u_n$ and
$(T_i^*-I)u_n$ tend to zero. Telescoping a fixed finite product of these
operators gives
\[
 \bT^\alpha u_n-u_n\longrightarrow0,
 \qquad (\bT^\alpha)^*u_n-u_n\longrightarrow0
 \qquad(\alpha\in\Nzero^\kappa).
\]
In particular, $\norm{\bT^\alpha u_n}^2\to1$ and
\[
 \bigl((\bT^\alpha)^*\bT^\alpha-I\bigr)u_n
 = (\bT^\alpha)^*(\bT^\alpha u_n-u_n)
   +((\bT^\alpha)^*u_n-u_n)\longrightarrow0.
\]
Finally, $T_1\cdots T_\kappa=\mu^{-1}P$ has norm one.
Neither spectral mapping nor this argument requires separability.
\end{proof}

\begin{proof}[Proof of Theorem~\ref{thm:main}:
\textup{(i)}$\Leftrightarrow$\textup{(ii)}$\Leftrightarrow$\textup{(iii)}]
Fix a real exponent $p>0$. We prove the positive-power implication by
induction on $\kappa$. Proposition~\ref{prop:single} gives the case
$\kappa=1$. Let $\kappa\geq2$ and assume the assertion for
$(\kappa-1)$-tuples on every nonzero complex Hilbert space.

\smallskip
\noindent\textsc{Step 1: an isometric product.}
Suppose that $V=S_1\cdots S_\kappa$ is an isometry and $\bS$ satisfies
$(\mathrm P_p)$. Let $U$ be its
minimal unitary extension on
$K=\overline{\bigcup_{n\geq0}U^{-n}H}$; see \cite{Con91}.
The subspaces $U^{-n}H$ increase, and their union $\mathcal D$ is dense.
Define
\begin{equation}\label{eq:unitary-lift}
 B_i(U^{-n}h)=U^{-n}S_i h,\qquad h\in H.
\end{equation}
This is well-defined: if $U^{-n}h=U^{-l}k$ with $l\geq n$, then
$k=V^{l-n}h$, and $S_iV=VS_i$ makes the two definitions agree.
Moreover,
\[
 \|B_iU^{-n}h\|=\|S_i h\|\leq\|S_i\|\|U^{-n}h\|.
\]
Thus the $B_i$ extend to bounded operators on $K$.
Formula~\eqref{eq:unitary-lift}, first on $\mathcal D$ and then by
continuity, gives mutual commutativity, commutation with $U$, and
$B_1\cdots B_\kappa=U$. It also gives
\[
 \bB^\alpha U^{-n}h=U^{-n}\bS^\alpha h,
 \qquad
 \|\bB^\alpha U^{-n}h\|^{2p}=\|\bS^\alpha h\|^{2p}.
\]
Hence $(\mathrm P_p)$ holds on $\mathcal D$ and therefore on $K$,
since every finite positivity quadratic form is continuous in its vector.

Each $B_i$ is invertible, with
\[
 B_i^{-1}=U^{-1}\prod_{l\ne i}B_l.
\]
Thus $\bA=(B_1,\ldots,B_{\kappa-1})$ has nonzero product
and inherits $(\mathrm P_p)$, so the induction hypothesis makes it
jointly subnormal. Its squared-orbit functions extend positively to
$\Z^{\kappa-1}$ with the identity involution. Indeed, for finitely many
$\beta_r\in\Z^{\kappa-1}$ choose $\gamma\in\Nzero^{\kappa-1}$
with $\beta_r+\gamma\geq0$ coordinatewise and put
$g=\bA^{-2\gamma}h$. Then
\[
 \bigl[\|\bA^{\beta_r+\beta_s}h\|^2\bigr]_{r,s}
 =\bigl[\|\bA^{(\beta_r+\gamma)+(\beta_s+\gamma)}g\|^2\bigr]_{r,s}
 \geq0
\]
by \eqref{eq:LL}. This proves Laurent positivity without requiring
normal extensions of the inverse operators.

Write $\alpha'=(\alpha_1,\ldots,\alpha_{\kappa-1})$.
Since $B_\kappa=U(B_1\cdots B_{\kappa-1})^{-1}$ and $U$ is unitary,
\begin{equation}\label{eq:Laurent}
 \|\bB^\alpha h\|^2
 =\|\bA^{\alpha'-\alpha_\kappa\boldsymbol1}h\|^2.
\end{equation}
Pulling back the Laurent positive definite function by the additive map
$\alpha\mapsto\alpha'-\alpha_\kappa\boldsymbol1$ and applying
\eqref{eq:LL} proves joint subnormality of $\bB$, hence of its restriction
$\bS$ to the common invariant subspace $H$.

\smallskip
\noindent\textsc{Step 2: normalization and conditional positivity.}
Return to the general case, with $P=S_1\cdots S_\kappa\ne0$. Restricting $(\mathrm P_p)$
to the rays $ne_i$ and $n\be$, and using
Proposition~\ref{prop:single}, shows that every $S_i$ and $P$ are
subnormal. Thus the components are hyponormal and $P$ is normaloid.
Take the scalars in Lemma~\ref{lem:character} and set
$T_i=\lambda_i^{-1}S_i$. This scaling multiplies each powered orbit
function by the positive character
$\prod_i|\lambda_i|^{-2p\alpha_i}$, so it preserves $(\mathrm P_p)$
by positive diagonal congruence. The product
$C=T_1\cdots T_\kappa$ has norm one, and
Lemmas~\ref{lem:character} and~\ref{lem:translation} imply that
\begin{equation}\label{eq:a-f}
 a_f(\alpha)=\|\bT^\alpha f\|^2
\end{equation}
is conditionally positive definite for every $f\in H$.
Only $C$, not the individual $T_i$, is required to be a contraction.

\smallskip
\noindent\textsc{Step 3: the asymptotic isometric product.}
Since $C$ is a contraction, $C^{*n}C^n$ decreases strongly to an
operator $D$ with $0\leq D\leq I$. Put
\[
 H_D=\overline{\operatorname{ran}D^{1/2}},\qquad
 Jf=D^{1/2}f,\qquad
 \|Jf\|^2=\lim_n\|C^nf\|^2.
\]
Commutativity gives
\[
 \|JT_if\|^2=\lim_n\|T_iC^nf\|^2
 \leq\|T_i\|^2\|Jf\|^2.
\]
Hence $A_iJf=JT_if$ is well-defined and extends boundedly from the
dense subspace $JH$ to $H_D$. These intertwining identities and density
give commutativity of the $A_i$, together with
$\bA^\alpha Jf=J\bT^\alpha f$.
Their product is an isometry because
\[
 \|(A_1\cdots A_\kappa)Jf\|^2
 =\|JCf\|^2=\lim_n\|C^{n+1}f\|^2=\|Jf\|^2.
\]
Furthermore,
\begin{equation}\label{eq:asymptotic-orbits}
 \|\bA^\alpha Jf\|^{2p}
 =\left(\lim_n\|C^n\bT^\alpha f\|^2\right)^p
 =\lim_n\|\bT^\alpha C^nf\|^{2p}.
\end{equation}
Pointwise closure of positive definiteness gives $(\mathrm P_p)$ on
$JH$; continuity of the finite quadratic forms extends it to $H_D$.
If $H_D\ne\{0\}$, Step~1 therefore makes $\bA$ jointly subnormal.
Thus, in this case,
\[
 b_f(\alpha):=\|\bA^\alpha Jf\|^2
 =\lim_n a_f(\alpha+n\be)
\]
is positive definite. When $H_D=\{0\}$ the same limit is zero, and
we set $b_f=0$. Lemma~\ref{lem:asymptotic} now makes $a_f$ positive
definite in either case. Criterion~\eqref{eq:LL} proves joint
subnormality of $\bT$, and multiplication of a commuting normal
extension by the scalars $\lambda_i$ gives one for $\bS$.
This completes the induction.

For $p=j\in\N$, joint subnormality gives the moment representation,
support, and uniqueness established after \eqref{eq:product-measure}.
A positive moment representation implies positive definiteness, and the
reverse implication has just been proved. This gives
\textup{(i)}$\Leftrightarrow$\textup{(ii)}$\Leftrightarrow$\textup{(iii)};
the tensor equivalences are proved in
Section~\ref{sec:tensor-applications}.
\end{proof}

\begin{corollary}\label{cor:conditional-power}
Let $\bT$ be a commuting tuple of contractions with nonzero product,
and let $p\in(0,\infty)$. If $\alpha\mapsto\norm{\bT^\alpha f}^{2p}$ is
conditionally positive definite for every $f\in H$, then $\bT$ is
jointly subnormal. For $p\in\N$, the converse holds.
\end{corollary}

\begin{proof}
Commutativity and contractivity make each powered orbit function
nonnegative and coordinatewise nonincreasing. Lemma~\ref{lem:asymptotic}
therefore turns conditional positivity into $(\mathrm P_p)$, and
Theorem~\ref{thm:main} applies. For integral $p$, the converse follows
from the moment construction \eqref{eq:product-measure}.
\end{proof}

For $0<p\leq1$, the nonzero-product assumption in
Corollary~\ref{cor:conditional-power} can be omitted: the same
limit argument gives $(\mathrm P_p)$, after which
Theorem~\ref{thm:universal-range} applies (or
Proposition~\ref{prop:single} in one variable).

\section{A sharp family of zero-product counterexamples}\label{sec:fork}

We use a weighted version of Lubin's zero-product example
\cite[Section~2]{Lub78}. The case $\kappa=2$ and $q_1=q_2=1$ below
is exactly his pair of commuting quasinormal operators without a
commuting normal extension. The parameters determine sharp thresholds
for the powered orbit tests and the componentwise tensor-power tests.

Fix an integer $\kappa\geq2$ and real parameters
$q_1,\ldots,q_\kappa\in(0,1]$. Put $q=(q_1,\ldots,q_\kappa)$.
Let $H$ have orthonormal basis
\[
 \{e_0\}\ \cup\ \{e_{i,n}:i\in\{1,\ldots,\kappa\},\ n\in\N\}.
\]
Define $W_i\in\BH$ by
\begin{equation}\label{eq:fork}
 W_i e_0=\sqrt{q_i}\,e_{i,1},\qquad
 W_i e_{i,n}=e_{i,n+1},\qquad
 W_i e_{l,n}=0\quad(l\ne i).
\end{equation}
Here $i,l\in\{1,\ldots,\kappa\}$ and $n\in\N$.
Each $W_i$ has norm one. Distinct components have zero product and
therefore commute, and $e_0$ is a joint cyclic vector.

\begin{proposition}\label{prop:fork-threshold}
For the tuple \eqref{eq:fork} and every real exponent $p>0$, the following
conditions are equivalent:
\begin{enumerate}
\item $\bW$ satisfies \textup{$(\mathrm P_p)$};
\item every powered orbit-norm function has a positive representing
measure on $\{\zero,e_1,\ldots,e_\kappa\}$;
\item $p\geq1$ and $\sum_{i=1}^\kappa q_i^p\leq1$.
\end{enumerate}
The tuple $\bW$ is jointly subnormal if and only if
$\sum_i q_i\leq1$. Every individual $W_i$ is subnormal.
\end{proposition}

\begin{proof}
Write
$f=f_0e_0+\sum_{i=1}^{\kappa}\sum_{n=1}^{\infty}f_{i,n}e_{i,n}$,
with $f_0,f_{i,n}\in\C$, and set
\[
 \begin{aligned}
 x_0&=|f_0|^2,&
 x_i&=\sum_{n=1}^{\infty}|f_{i,n}|^2,\\
 M&=x_0+\sum_{i=1}^{\kappa}x_i,&
 A_i&=q_i x_0+x_i\quad(1\leq i\leq\kappa).
 \end{aligned}
\]
Direct calculation gives
\begin{equation}\label{eq:fork-moments}
 \norm{\bW^\alpha f}^2=
 \begin{cases}
 M,&\alpha=\zero,\\
 A_i,&\alpha=n e_i,\ n\in\N,\ 1\leq i\leq\kappa,\\
 0,&\alpha\text{ has at least two positive coordinates}.
 \end{cases}
\end{equation}
If $0<p<1$, take $f=e_{1,1}+e_{2,1}$.
The quadratic form at indices $\zero,e_1,e_2$ with coefficients
$1,-1,-1$ equals $2^p-2<0$, so (i) and (ii) fail.
Now assume (iii). Minkowski's inequality in $\ell^p$ gives
\begin{align*}
 \left(\sum_i A_i^p\right)^{1/p}
 &\leq x_0\left(\sum_i q_i^p\right)^{1/p}
       +\left(\sum_i x_i^p\right)^{1/p}\\
 &\leq x_0+\sum_i x_i=M.
\end{align*}
Hence
\begin{equation}\label{eq:fork-measure}
 \nu_{f,p}=\left(M^p-\sum_iA_i^p\right)\delta_{\zero}
             +\sum_i A_i^p\delta_{e_i}
\end{equation}
is positive and has the required moments. This proves (iii)$\Rightarrow$(ii)$\Rightarrow$(i).

Conversely, if (i) holds, the preceding obstruction gives $p\geq1$.
Put $f=e_0$ and use in \eqref{eq:pd} the indices
$\zero,e_1,\ldots,e_\kappa$ with coefficients $1,-1,\ldots,-1$.
The quadratic form is
\begin{equation}\label{eq:negative-form}
 1-\sum_iq_i^p.
\end{equation}
Thus (i) implies (iii). The joint-subnormality assertion follows by
setting $p=1$ and applying \eqref{eq:LL}.

For completeness, the joint extension when $\sum_iq_i\leq1$
has the following concrete model.
Let $\eta_i$ be normalized arclength measure on the coordinate circle
$\{z\in\C^\kappa:z_i\in\T,\ z_l=0\ (l\ne i)\}$, and set
\[
 \rho=\left(1-\sum_iq_i\right)\delta_{\zero}+\sum_iq_i\eta_i.
\]
The map
\[
 e_0\longmapsto1,\qquad
 e_{i,n}\longmapsto z_i^n/\sqrt{q_i}
\]
is an isometry into $L^2(\rho)$ and intertwines $W_i$ with
multiplication by $z_i$. These multiplication operators are commuting
and normal. For a single component $W_i$, its restriction to
$\C e_0\oplus\spancl\{e_{i,n}:n\geq1\}$ has the same one-coordinate
model with measure $(1-q_i)\delta_0+q_i\eta$, and $W_i$ is zero on the
orthogonal complement. Thus every $W_i$ is subnormal.
\end{proof}

\begin{proposition}\label{prop:fork-tensor}
For the tuple \eqref{eq:fork} and $j\in\N$, each of the following
conditions is equivalent to $\sum_iq_i^j\leq1$:
\begin{enumerate}
\item $(W_1^{\otimes j},\ldots,W_\kappa^{\otimes j})$ is jointly subnormal;
\item $(W_1^{\odot j},\ldots,W_\kappa^{\odot j})$ is jointly subnormal.
\end{enumerate}
\end{proposition}

\begin{proof}
If either tensor-power tuple is jointly subnormal, testing its squared
orbit norms on $f^{\otimes j}\in H^{\odot j}$ gives
\[
 \bigl\|(W_1^{\otimes j})^{\alpha_1}\cdots
 (W_\kappa^{\otimes j})^{\alpha_\kappa}f^{\otimes j}\bigr\|^2
 =\|\bW^\alpha f\|^{2j}.
\]
Hence $(\mathrm P_j)$ holds, and Proposition~\ref{prop:fork-threshold}
gives $\sum_iq_i^j\leq1$.

Conversely, suppose this inequality holds. Put
\[
 D_j=\spancl\{e_0^{\otimes j},e_{i,n}^{\otimes j}:
       1\leq i\leq\kappa,\ n\geq1\}.
\]
For $\mathcal E_i=\{e_0\}\cup\{e_{i,n}:n\geq1\}$, let $M_i$ be
the closed span of the nonconstant basis words with factors in
$\mathcal E_i$, and let $R_j$ be the closed span of words containing
factors from at least two distinct arms. Partitioning the tensor basis gives
\[
 H^{\otimes j}=D_j\oplus\bigoplus_{i=1}^{\kappa}M_i\oplus R_j.
\]
This is a common reducing decomposition. Indeed, the adjoint actions are
$W_i^*e_0=0$, $W_i^*e_{i,1}=\sqrt{q_i}\,e_0$,
$W_i^*e_{i,n}=e_{i,n-1}$ for $n\geq2$, and $W_i^*e_{l,n}=0$ for
$l\ne i$. Together with \eqref{eq:fork}, these show that $D_j$ carries
the fork with parameters $q_i^j$. On $M_i$, only the $i$th component
can act nontrivially: its forward map preserves nonconstant words,
and its adjoint either annihilates a word containing $e_0$ or applies
an injective predecessor map. Every component and its adjoint vanish
on $R_j$.

The tuple on $D_j$ is jointly subnormal by
Proposition~\ref{prop:fork-threshold}. On $M_i$ its only nonzero
component is a reducing restriction of the subnormal operator
$W_i^{\otimes j}$; a normal extension is obtained by tensoring the
normal extension of $W_i$. Adjoining zero components and taking the
finite orthogonal sum give a commuting normal extension of the full
tuple. Restriction to the common invariant subspace $H^{\odot j}$
gives the symmetric assertion. This also covers $j=1$, when
$M_i=R_j=\{0\}$.
\end{proof}

\begin{proof}[Proof of Theorem~\ref{thm:counter-intro}]
Take $q_i=\kappa^{-1/2}$ for every $i$. Then
\[
 \sum_iq_i=\sqrt\kappa>1,
 \qquad
 \sum_iq_i^p=\kappa^{1-p/2}\leq1\quad(p\geq2).
\]
Apply Propositions~\ref{prop:fork-threshold} and
\ref{prop:fork-tensor}. For a prescribed real $p>1$, instead take
$q_i=\kappa^{-1/p}$; then $\sum_iq_i^p=1$ but
$\sum_iq_i=\kappa^{1-1/p}>1$.
\end{proof}

\begin{remark}\label{rem:kappa-two}
For a particularly concrete pair, take $\kappa=2$ and $q_1=q_2=2/3$.
For every integer $j\geq2$, the inequality $q_1^j+q_2^j\leq8/9<1$ holds,
so the powered moment test and both tensor-power tests hold for every such $j$.
Nevertheless, the squared orbit norms of $e_0$ give the negative
quadratic form $1-q_1-q_2=-1/3$. This obstruction uses only the three
indices $(0,0),(1,0),(0,1)$.
\end{remark}

\section{Exponents below one and the unrestricted range}
\label{sec:small-powers}

For real exponents $0<p<1$, a rigidity property of monomial norms
removes the nonzero-product assumption. The next proof realizes the
sparse-matrix obstruction of \cite[equation~(3.4)]{GKR16} as a limit
of orbit matrices.

\begin{lemma}\label{lem:norm-multiplicativity}
Let $p$ be a real number with $0<p<1$, and let $A,B\in\BH$
be commuting operators such that $(A,B)$ satisfies $(\mathrm P_p)$.  Then
\[
 \norm{AB}=\norm A\,\norm B.
\]
\end{lemma}

\begin{proof}
If either operator is zero, the assertion is immediate. Otherwise,
positive rescaling preserves $(\mathrm P_p)$ by diagonal congruence,
so assume $\|A\|=\|B\|=1$. The $2\times2$ coordinate tests make
both operators paranormal, as in the proof of
Proposition~\ref{prop:single}. They are therefore normaloid, and
\[
 \|A^k\|=\|B^k\|=1\qquad(k\in\N);
\]
see \cite[Addendum, p.~598]{Fur67}.

Suppose that $\delta=\|AB\|<1$. For each integer $n\geq2$, put
$X_n=A^n$, $Y_n=B^n$, and choose unit vectors $x_n,y_n$ with
\[
 \|X_n^3x_n\|>1-1/n,\qquad \|Y_n^3y_n\|>1-1/n.
\]
Set $u_n=X_nx_n$ and $v_n=Y_ny_n$. Contractivity gives, for
$j\in\{0,1,2\}$,
\[
 \|X_n^ju_n\|\longrightarrow1,\qquad
 \|Y_n^jv_n\|\longrightarrow1.
\]
Since $X_nY_n=(AB)^n$, for $j\in\{1,2\}$ we also have
\[
 \|Y_n^ju_n\|\leq\delta^n,\qquad
 \|X_n^jv_n\|\leq\delta^n.
\]
Choose $|\eta_n|=1$ with
$\operatorname{Re}\langle u_n,\eta_nv_n\rangle=0$ and put
$h_n=u_n+\eta_nv_n$. Then $\|h_n\|^2\to2$,
$\|X_n^jh_n\|,\|Y_n^jh_n\|\to1$ for $j=1,2$, and
$\|X_nY_nh_n\|\leq\delta^n\|h_n\|\to0$.
Applying $(\mathrm P_p)$ at the indices $(0,0),(n,0),(0,n)$ and
passing to the limit gives the entrywise $p$th power of $B(2,1,1)$:
\[
 \begin{pmatrix}
  2^p&1&1\\
  1&1&0\\
  1&0&1
 \end{pmatrix}\geq0.
\]
Its quadratic form at $(1,-1,-1)$ equals $2^p-2<0$, a contradiction.
\end{proof}

\begin{proof}[Proof of Theorem~\ref{thm:universal-range}]
First suppose that $p$ is real, $0<p<1$, and that $\bS$ satisfies
$(\mathrm P_p)$. Fix $\alpha,\beta\in\Nzero^\kappa$, and put
$A=\bS^\alpha$ and $B=\bS^\beta$.
The pair $(A,B)$ satisfies $(\mathrm P_p)$ because the map
$\Nzero^2\ni(i,j)\mapsto i\alpha+j\beta\in\Nzero^\kappa$
preserves addition. The norm identity
is immediate on the zero subspace. On every nonzero closed subspace
invariant under both $A$ and $B$, the restricted pair has the same
positivity property. Lemma~\ref{lem:norm-multiplicativity} therefore
proves the norm identity in Theorem~\ref{thm:universal-range}.

The subspace $M=\ker(AB)$ is invariant under $A$ and $B$.
The norm identity gives $A|_M=0$ or $B|_M=0$; since
$\ker A,\ker B\subseteq M$, this yields
\[
 \ker\bS^{\alpha+\beta}\in\{\ker\bS^\alpha,\ker\bS^\beta\},
\]
which also proves the assertion about inclusion.

Delete the zero coordinates of $\bS$.  If none remain, the original
tuple is normal.  Otherwise, repeated use of
the norm identity just proved, with $M=H$, shows that the product of
the remaining coordinates has norm equal to the product of their
positive norms. This product is therefore nonzero. The remaining tuple inherits
$(\mathrm P_p)$ by inserting zeros in the deleted coordinates of every
multi-index. Theorem~\ref{thm:main}
applies to the remaining tuple (or Proposition~\ref{prop:single}
if only one coordinate remains).  Adjoining zero operators to its
commuting normal extension proves joint subnormality of $\bS$.

At $p=1$, the conclusion follows from the squared-orbit criterion.
For every prescribed real $p>1$ and every integer $\kappa\geq2$,
Theorem~\ref{thm:counter-intro} supplies a commuting $\kappa$-tuple
which satisfies $(\mathrm P_p)$ and is not jointly subnormal.
This completes the proof.
\end{proof}

\begin{remark}
For $p=1/k$, $k\in\N$, the implication to $(\mathrm P_1)$ also
follows directly from the Schur product theorem.  The argument above
covers every $p\in(0,1)$ and yields both norm multiplicativity and the ordering of monomial kernels.
\end{remark}

\section{Entire functions and scalar stabilization}\label{sec:entire}

For commuting contractions, the entire-function criterion with a positive
linear coefficient is \cite[Theorem~5.1]{Sto91}.
Theorem~\ref{thm:intro-entire} adds necessity of that coefficient and
the unrestricted polynomial formulation. Under the nonzero-product
hypothesis, Theorem~\ref{thm:main} also permits a vanishing linear term.

We collect the scaling consequences used in both proofs below; compare
\cite[Lemma~5.2]{Sto91}. Let $\varphi(z)=\sum_{n\geq0}a_nz^n$ be a nonconstant entire
function with $a_n\geq0$. Let $j\in\N$ be the first index with
$a_j>0$, and
put $b_f(\alpha)=\|\bT^\alpha f\|^2$ for a commuting bounded tuple
$\bT\in\BH^\kappa$. Since $b_{\sqrt t\,f}=t b_f$, the pointwise limit
\[
 \frac{\varphi(t b_f)-a_0}{a_jt^j}\longrightarrow b_f^j
 \qquad(t\downarrow0)
\]
shows that conditional positivity of all $\varphi\circ b_f$ implies
that of all $b_f^j$: the constant term vanishes in every zero-sum
quadratic form. If $a_0=0$, the same limit preserves ordinary positive
definiteness. If $\varphi$ is a polynomial of degree $D\in\N$, the
additional limit
\[
 \frac{\varphi(t b_f)}{a_Dt^D}\longrightarrow b_f^D
 \qquad(t\to\infty)
\]
shows that positivity of all transformed orbit functions implies
$(\mathrm P_D)$, regardless of $a_0$. These limits hold also at zero
orbit values and require no contractivity.

We also use this consequence of Theorem~\ref{thm:main}: a commuting
bounded tuple satisfying $(\mathrm P_p)$ for some real $p>0$ is jointly
subnormal if all $b_f$ are conditionally positive definite. Only the
zero-product case needs explanation. Then $b_f(\alpha+n\be)=0$ for
$n\in\N$, so Lemma~\ref{lem:asymptotic}, with limiting function zero,
makes every $b_f$ positive definite; apply \eqref{eq:LL}.

\begin{proof}[Proof of Theorem~\ref{thm:intro-entire}]
The implication (i)$\Rightarrow$(ii) for contractions is
\cite[Theorem~5.1]{Sto91}. For (i)$\Rightarrow$(iii), the small-scale
limit above converts conditional positivity of the transformed orbit
functions into that of $b_f$, and \cite[Theorem~4.1]{Sto91} applies.
The converse implication within each test, from joint subnormality to
positivity of the transformed orbits, follows from the Schur product
theorem and pointwise limits; it also holds without contractivity.

If $a_1=0$, choose $q_i=\kappa^{-1/j}$ in \eqref{eq:fork}, where
$j\geq2$ is the first index with $a_j>0$. This contraction tuple is not
jointly subnormal but satisfies $(\mathrm P_n)$ for every integer
$n\geq j$, by Proposition~\ref{prop:fork-threshold}. Hence every
$\varphi\circ b_f=a_0+\sum_{n\geq j}a_nb_f^n$ is positive definite.
This disproves both universal equivalences, also for unrestricted
bounded tuples.

For the unrestricted positive-definite assertion with $a_1>0$, if
$a_0=0$, the small-scale limit gives $(\mathrm P_1)$ and \eqref{eq:LL}
applies. If $\varphi$ is polynomial of degree $D$, the two scaling
limits instead give $(\mathrm P_D)$ and conditional positivity of
all $b_f$. The consequence proved above gives joint subnormality.

For the polynomial moment formulation, a jointly subnormal tuple has
representing measures $\nu_{f,k}$ for $b_f^k$ by
\eqref{eq:product-measure}, and
\[
 a_0\delta_{\be}+\sum_{k=1}^{D}a_k\nu_{f,k}
\]
represents $\varphi\circ b_f$. Conversely, a representing measure
implies positive definiteness. For the fork tuple above, the same sum
uses its measures from Proposition~\ref{prop:fork-threshold} for all
nonzero terms $k\geq j$. Thus $a_1>0$ is necessary also for the
universal moment formulation.
\end{proof}

For nonzero products the broader entire-function criterion is restored.

\begin{corollary}\label{cor:entire-nonzero}
Let $\kappa\in\N$, and let
$\bT=(T_1,\ldots,T_\kappa)\in\BH^\kappa$ be a commuting tuple of
contractions with $T_1\cdots T_\kappa\ne0$. Let
$\varphi:\C\to\C$ be a nonconstant entire function with nonnegative
real Taylor coefficients. Joint subnormality of
$\bT$ is equivalent to positive definiteness, and also to conditional
positive definiteness, of
$\alpha\mapsto\varphi(\norm{\bT^\alpha f}^2)$ for every $f\in H$.
If $\varphi(0)=0$ or $\varphi$ is a polynomial, the equivalence
between joint subnormality and positive definiteness remains valid for
arbitrary commuting bounded tuples with nonzero product, without
contractivity. For polynomial $\varphi$, the positive-definiteness
condition may also be replaced by the existence, for every $f\in H$,
of a finite positive representing measure on $[0,\infty)^\kappa$.
\end{corollary}

\begin{proof}
Let $j$ be the first positive index with $a_j>0$.
For contractions, the small-scale limit at the start of this section
makes all $b_f^j$ conditionally positive definite, and
Corollary~\ref{cor:conditional-power} applies.
Without contractivity, ordinary positivity gives $(\mathrm P_j)$ if
$a_0=0$, or $(\mathrm P_D)$ if $\varphi$ is polynomial of degree $D$.
In either case, Theorem~\ref{thm:main} gives joint subnormality.
The converse and the polynomial moment formulation follow from the
Schur product argument and the finite measure sum in the preceding proof.
\end{proof}

The next corollary removes a size restriction from another consequence
of \cite[Theorem~5.1]{Sto91}. If $r_i>0$ and $r_i\geq\norm{S_i}$
for every $i$, normalization to the contractions $S_i/r_i$ reduces the
integral-power test with $c=1$ to the transform $(1+x)^j$ in that theorem.
The nonzero-product criterion allows arbitrary positive scalars and also
gives sufficiency for every positive real exponent.

\begin{corollary}\label{cor:stabilized}
Let $\kappa,j\in\N$, let $\bS\in\BH^\kappa$ be commuting, and fix
$r=(r_1,\ldots,r_\kappa)\in(0,\infty)^\kappa$.
For $\alpha\in\Nzero^\kappa$, put
$r^{2\alpha}=\prod_{i=1}^{\kappa}r_i^{2\alpha_i}$.
Then $\bS$ is jointly subnormal if and only if
\begin{equation}\label{eq:stabilized}
 \alpha\longmapsto\bigl(\norm{\bS^\alpha f}^2+c r^{2\alpha}\bigr)^j
 \quad\text{is positive definite for every }f\in H,\ c\in[0,\infty).
\end{equation}
For every real $p>0$, the analogous condition with exponent $p$ still
implies joint subnormality. No size restriction on the positive $r_i$
and no contractivity assumption on the $S_i$ are required.
\end{corollary}

\begin{proof}
Put $\widehat S_i=S_i\oplus r_iI_\C$ on $H\oplus\C$.
This commuting tuple has nonzero product, and
\[
 \norm{\widehat{\bS}^{\alpha}(f,z)}^2
 =\norm{\bS^\alpha f}^2+|z|^2r^{2\alpha}.
\]
Since $|z|^2$ ranges over $[0,\infty)$, the stated test with exponent
$p>0$ is exactly $(\mathrm P_p)$ for $\widehat{\bS}$.
Theorem~\ref{thm:main} gives its joint subnormality, hence that of its
restriction to $H\oplus\{0\}$. Conversely, a commuting normal extension
of $\bS$, direct-summed with the scalar tuple, extends $\widehat{\bS}$.
For $p=j\in\N$, the integer-power implication in
Theorem~\ref{thm:main} then gives \eqref{eq:stabilized}.
\end{proof}

For a single operator, the nonzero hypothesis can be omitted: the only
additional case is $S=0$. Its powered orbit sequence is represented by
$\norm f^{2j}\delta_0$ for $j\in\N$, and its entire transform by
\[
 \bigl(\varphi(\norm f^2)-\varphi(0)\bigr)\delta_0
 +\varphi(0)\delta_1.
\]
These measures are positive. Thus the scalar versions of
Theorem~\ref{thm:main}, Proposition~\ref{prop:single}, and
Corollaries~\ref{cor:conditional-power} and~\ref{cor:entire-nonzero}
include the zero operator; the powered Stieltjes measures remain unique
and supported in $[0,\norm S^{2j}]$.
For every integer $j\geq2$, this answers the question in
\cite[p.~237]{Sto91}. The entire-function conclusion answers
\cite[Problem~1.1.2]{JJS22} and removes the algebraic hypothesis from
the subnormality assertion of \cite[Theorem~6.3]{Sto91}:
for a contraction $S$, every nonconstant entire function with
nonnegative coefficients gives the all-vector orbit criterion.
The same holds for arbitrary bounded $S$ if $\varphi(0)=0$ or
$\varphi$ is a polynomial. For polynomials, one may equivalently require
Stieltjes representing measures for all transformed orbit sequences,
with no restriction on the constant coefficient. Hence the positive
linear coefficient in Theorem~\ref{thm:intro-entire} is a specifically
multivariable requirement. For general entire functions with a positive
constant coefficient, contractivity cannot be omitted; see
\cite[Example~5.4]{Sto91}.

\section{Symmetric tensor powers}\label{sec:tensor-applications}

For $A\in\BH$ and $m\in\N$, let $U_\pi$ permute the $m$ tensor factors
according to $\pi\in\mathfrak S_m$. The orthogonal projection onto the symmetric
tensor space $H^{\odot m}$ is
\[
 P_m=\frac1{m!}\sum_{\pi\in\mathfrak S_m}U_\pi.
\]
Since the permutation operators commute with $A^{\otimes m}$ and
$(A^*)^{\otimes m}$, this subspace reduces $A^{\otimes m}$, and, for every $n\in\Nzero$,
\[
 (A^{\odot m})^*=(A^*)^{\odot m},\qquad
 (A^{\odot m})^n=(A^n)^{\odot m}.
\]
Tensor powers of tuples are understood componentwise; for further
background on symmetric tensor products, see \cite{GOY25}.

\begin{proof}[Proof of Theorem~\ref{thm:main}:
\textup{(i)}$\Leftrightarrow$\textup{(iv)}$\Leftrightarrow$\textup{(v)}]
Fix $j\in\N$. Taking componentwise tensor powers of a commuting
normal extension gives \textup{(i)}$\Rightarrow$\textup{(iv)}.
Restriction to the common invariant subspace $H^{\odot j}$ gives
\textup{(iv)}$\Rightarrow$\textup{(v)}.
If \textup{(v)} holds, the squared orbit norms of the symmetric
tensor-power tuple are positive definite. Applying this fact to
$f^{\otimes j}\in H^{\odot j}$ gives positive definiteness of
\[
 \alpha\longmapsto
 \bigl\|(\bS^\alpha f)^{\otimes j}\bigr\|^2
 =\|\bS^\alpha f\|^{2j}.
\]
Thus \textup{(ii)} holds. The implication
\textup{(ii)}$\Rightarrow$\textup{(i)}, proved in
Section~\ref{sec:nonzero}, now gives \textup{(i)}.
For a single operator the only excluded case is the zero operator,
for which \textup{(i)}, \textup{(iv)}, and \textup{(v)} all hold.
\end{proof}

The one-operator full-tensor criterion is classical: subnormality of a
tensor product of nonzero operators reflects subnormality of its factors;
see \cite[Theorem~1]{Mag85} and \cite[Theorem~2.4(ii)]{Sto96}.
Iteration gives the assertion for every integer tensor order.
For symmetric powers, the preceding proof shows that a bounded operator
$A$ is subnormal if and only if one, equivalently every, $A^{\odot m}$
with integer $m\geq2$ is subnormal. This answers the symmetric-square
question in \cite[p.~139]{Sto96}, where the injective weighted-shift
case was established. The same general symmetric-power assertion appears
in the public candidate \cite[Theorem~1]{MDW26}, whose archive labels
it as unverified. Our proof does not depend on that candidate.
The joint-tuple assertion above follows from our orbit-norm theorem;
it is not a consequence of the scalar full-tensor criterion alone.
The zero-product examples in Section~\ref{sec:fork} show why its
product hypothesis cannot simply be omitted.
When the composition operator $C_A$ is bounded in the reproducing-kernel
setting of \cite{SS17}, the tensor-power criterion in
Theorem~\ref{thm:main} and the Fock-type
model in \cite[Theorem~7.2]{SS17} remove the assumption $\Phi'(0)\ne0$
from \cite[Proposition~10.5]{SS17}. The model for $C_A^*$ uses symmetric powers of
$QAQ$, where $Q$ is a conjugation; the model for $C_A$ uses $QA^*Q$.
Subnormality is invariant under conjugation. A nonconstant $\Phi$ has a positive coefficient of some
degree $m\geq1$, so that summand can replace the linear summand.
This answers the bounded case of the question following that proposition.
This bounded conclusion is also recorded in \cite[Corollary~1]{MDW26}.

The preceding proof uses pure tensors and the orbit-norm criterion.
For comparison, Proposition~\ref{prop:mixed-recovery} records a mixed-tensor
recovery argument. The identity below and its approximate-eigenvector
application also occur, with a different normalization, in
\cite[Lemma~2 and the proof of Theorem~1]{MDW26}. We retain a short
verification because that source is an unverified candidate, and include
the complementary eigenvalue case, which gives an invariant copy of a
reducing part of the original operator.

For an integer $m\geq2$ and $x,y\in H$, define
\[
 \Xi_m(x,y)=\frac1{\sqrt m}\sum_{r=0}^{m-1}
 y^{\otimes r}\otimes x\otimes y^{\otimes(m-1-r)}.
\]
Zeroth tensor powers are omitted. The sum is invariant under every
permutation of the factors, so $\Xi_m(x,y)\in H^{\odot m}$.
Separating the diagonal and off-diagonal terms in its squared norm gives
\begin{equation}\label{eq:mixed-norm}
 \|\Xi_m(x,y)\|^2
 =\|x\|^2\|y\|^{2(m-1)}
 +(m-1)|\langle x,y\rangle|^2\|y\|^{2(m-2)}.
\end{equation}
For $m=2$ the last factor is interpreted as $1$, including when $y=0$.
In particular, for every unit vector $e\in H$, the linear map
$x\mapsto\Xi_m(x,e)$ is an isometry on $e^\perp$.
Moreover, for $A\in\BH$ and $n\in\Nzero$,
\begin{equation}\label{eq:mixed-action}
 (A^{\odot m})^n\Xi_m(x,y)=\Xi_m(A^nx,A^ny).
\end{equation}

For the symmetric square this reads
\[
 \Xi_2(x,e)=\frac{x\otimes e+e\otimes x}{\sqrt2},
 \qquad
 \|(A^{\odot2})^n\Xi_2(x,e)\|^2
 =\|A^nx\|^2\|A^ne\|^2+|\langle A^nx,A^ne\rangle|^2.
\]

\begin{proposition}\label{prop:mixed-recovery}
Let $A\ne0$ be a bounded hyponormal operator, and let $m\geq2$ be an integer.
There exists $\lambda\in\sigma(A)$ with $|\lambda|=\|A\|>0$.
For every such $\lambda$, the following alternatives hold.
\begin{enumerate}
\item If $Ae=\lambda e$ for a unit vector $e$, then $e^\perp$ reduces
$A$, and the map $Wx=\Xi_m(x,e)$ is an isometry from $e^\perp$ into
$H^{\odot m}$ satisfying
\[
 A^{\odot m}W=\lambda^{m-1}W(A|_{e^\perp}).
\]
\item If $\lambda$ is not an eigenvalue, there are unit vectors $e_l$
such that $e_l\rightharpoonup0$ and $(A-\lambda I)e_l\to0$, and,
for every $x\in H$ and every $n\in\Nzero$,
\begin{equation}\label{eq:mixed-recovery}
 \lim_{l\to\infty}
 \|(A^{\odot m})^n\Xi_m(x,e_l)\|^2
 =|\lambda|^{2n(m-1)}\|A^nx\|^2.
\end{equation}
\end{enumerate}
\end{proposition}

\begin{proof}
Since a hyponormal operator is normaloid \cite{Con91}, compactness of
$\sigma(A)$ gives a point $\lambda$ of modulus $\|A\|>0$. Fix any
such point. Hyponormality of $A-\lambda I$ gives
\begin{equation}\label{eq:mixed-hyponormality}
 \|(A^*-\overline\lambda I)y\|
 \leq\|(A-\lambda I)y\|\qquad(y\in H).
\end{equation}

Suppose first that $Ae=\lambda e$ and $\|e\|=1$.
Equation~\eqref{eq:mixed-hyponormality} gives
$A^*e=\overline\lambda e$. Hence $\C e$ and $e^\perp$ reduce $A$.
Equation~\eqref{eq:mixed-norm} makes $Wx=\Xi_m(x,e)$ an isometry on
$e^\perp$. Since $Ax\in e^\perp$, multilinearity gives
\[
 A^{\odot m}Wx
 =\Xi_m(Ax,Ae)
 =\Xi_m(Ax,\lambda e)
 =\lambda^{m-1}W(Ax).
\]
This proves (i), including invariance of the range of $W$.

Now suppose that $\lambda$ is not an eigenvalue. A point of maximum
modulus in the spectrum lies on its boundary. The inclusion of the
spectral boundary in the approximate point spectrum
\cite[Chapter~VII, Proposition~6.7]{Con90} therefore supplies unit
vectors $e_l$ such that $(A-\lambda I)e_l\to0$.
Since $\ker(A-\lambda I)=0$, the range of
$A^*-\overline\lambda I$ is dense, and
\[
 \langle e_l,(A^*-\overline\lambda I)y\rangle
 =\langle(A-\lambda I)e_l,y\rangle\longrightarrow0.
\]
Boundedness of $(e_l)$ therefore gives $e_l\rightharpoonup0$.

For fixed $n\geq1$, the factorization
\[
 A^n-\lambda^nI
 =\left(\sum_{r=0}^{n-1}\lambda^{n-1-r}A^r\right)(A-\lambda I)
\]
implies $A^ne_l-\lambda^ne_l\to0$. Together with weak convergence,
this gives
\[
 \|A^ne_l\|\longrightarrow|\lambda|^n,
 \qquad
 \langle A^nx,A^ne_l\rangle\longrightarrow0
 \quad(x\in H).
\]
These limits also hold for $n=0$. Substitute them into
\eqref{eq:mixed-norm}, using \eqref{eq:mixed-action}, to obtain
\eqref{eq:mixed-recovery}. The argument does not require separability.
\end{proof}

Hyponormality itself descends from a symmetric tensor power. Indeed,
if $A^{\odot m}$ is hyponormal, then its norm inequality, applied to
$x^{\otimes m}$, gives
\[
 \|A^*x\|^m
 =\|(A^{\odot m})^*x^{\otimes m}\|
 \leq\|A^{\odot m}x^{\otimes m}\|=\|Ax\|^m.
\]
Taking $m$th roots proves that $A$ is hyponormal.

Proposition~\ref{prop:mixed-recovery} thus provides an invariant-subspace
or asymptotic-orbit explanation of the scalar subnormality criterion
proved at the start of this section. Neither alternative requires
separability or injectivity.

\section{Halmos positivity and automatic commutativity}\label{sec:halmos}

Proposition~\ref{thm:intro-Halmos} is a powered reformulation of the bounded
Halmos criterion \cite[Theorem~3.2]{Sto98}, whose hypotheses do not
assume commutativity. We retain the ordered-monomial convention and the kernel $K_{\bS}$
from the introduction.
Scalar orbit-norm tests alone do not force commutativity. For example, let
\begin{equation}\label{eq:Pauli}
 U=\begin{pmatrix}1&0\\0&-1\end{pmatrix},\qquad
 V=\begin{pmatrix}0&1\\1&0\end{pmatrix}.
\end{equation}
These unitaries satisfy $UV=-VU$, but
$\norm{U^mV^nf}^{2p}=\norm f^{2p}$ for all $m,n\in\Nzero$,
$p\in(0,\infty)$, and $f\in\C^2$.
Thus every scalar norm-power test holds. Even the stabilized scalar
tests with $r_i=1$ are constant functions. The commutativity assumption
in Corollary~\ref{cor:stabilized} is therefore indispensable.

\begin{proof}[Proof of Proposition~\ref{thm:intro-Halmos}]
The equivalence of (i) and (ii) is \cite[Theorem~3.2]{Sto98};
for one operator, use \cite[Theorem~2.1]{Sto91}.
Condition (ii) is equivalent to positivity of $K_{\bS}$: in a finite
kernel quadratic form, group terms with the same multi-index, using
$g_\alpha=\sum_{\{r:\alpha_r=\alpha\}}c_rf_r$.
The Schur product theorem then gives (ii)$\Rightarrow$(iii).

Conversely, assume \textup{(iii)} and fix $z_r=(\alpha_r,f_r)$,
$1\leq r\leq m$. For real $t>0$, apply \textup{(iii)} to
$(\zero,0)$ and $(\alpha_r,\sqrt t\,f_r)$.
All entries in the first row and column are $1$. Taking the Schur
complement of the top-left entry therefore gives
\[
 \bigl[(1+tK_{\bS}(z_r,z_s))^j-1\bigr]_{r,s=1}^{m}\geq0.
\]
Divide by $jt$ and let $t\downarrow0$. The limit is
$[K_{\bS}(z_r,z_s)]_{r,s=1}^{m}$, so $K_{\bS}$ is positive definite
and \textup{(ii)} follows.
\end{proof}

\begin{remark}
The unmodified powered kernel $K_{\bS}^j$ does not in general force
commutativity. For the unitaries \eqref{eq:Pauli} and $j\in2\N$,
$U^{\odot j}$ and $V^{\odot j}$ are commuting unitaries. Their Halmos
kernel, restricted to vectors $f^{\otimes j}$, is $K_{(U,V)}^j$, which
is therefore positive definite. Nevertheless, $U$ and $V$ do not
commute. The constant term in Proposition~\ref{thm:intro-Halmos} prevents
this loss of the first-degree information. Moreover, the tuples in
Theorem~\ref{thm:counter-intro} satisfy positivity of $K_{\bW}^j$
for every integer $j\geq2$ without being jointly subnormal: apply the Halmos
criterion to their subnormal tensor-power tuples and restrict to pure
tensor powers. Thus unstabilized kernel powers can fail even for
commuting tuples.
\end{remark}

For every $j\in\N$, there is also an operator-level stabilization,
valid without any commutativity hypothesis:
\begin{equation}\label{eq:tensor-stabilized}
 \bS\text{ is jointly subnormal}
 \quad\Longleftrightarrow\quad
 \bigl((I_\C\oplus S_1)^{\odot j},\ldots,
       (I_\C\oplus S_\kappa)^{\odot j}\bigr)
 \text{ is jointly subnormal}.
\end{equation}
Indeed, with $H^{\odot0}=\C$ and $S_i^{\odot0}=I_\C$, the standard
decomposition
\[
 (\C\oplus H)^{\odot j}\simeq\bigoplus_{r=0}^jH^{\odot r}
\]
identifies the $i$th stabilized operator with
$\bigoplus_{r=0}^jS_i^{\odot r}$. Its degree-one summand is therefore
a common reducing copy of $\bS$, which proves the reverse implication.
For the forward implication, adjoin the identity on $\C$ to a commuting
normal extension of $\bS$ and take its componentwise symmetric powers.
These form a commuting normal extension of the stabilized tuple.

\section{A sharp finite test for scalar multiples of unitaries}
\label{sec:unitary-rigidity}

For $m\in\N$, $T\in\BH$, $h\in H$, and $p\in(0,\infty)$, put
\[
 H_m(T,h;p)=\bigl[\norm{T^{i+j}h}^{2p}\bigr]_{i,j=0}^{m-1}.
\]
When $p=1$ and $m\geq2$, positivity of this matrix for every $h$
is precisely $L(m-1)$-hyponormality in the terminology
of~\cite[Definition~1.3]{JPS10}.
For nonintegral $p$, the test of order $m=\lfloor p\rfloor+3$ forces
an invertible operator to be a scalar multiple of a unitary.

We use the following matrix theorem of Jain~\cite[Theorem~1.1]{Jai17}:
if $q\geq2$ is an integer, $x_0,\ldots,x_{q-1}\in(0,\infty)$ are
distinct, and $p\in(0,\infty)\setminus\N$, then
\begin{equation}\label{eq:jain-criterion}
 \bigl[(1+x_ix_j)^p\bigr]_{i,j=0}^{q-1}\geq0
 \quad\Longleftrightarrow\quad p>q-2.
\end{equation}
This criterion supplies the sharp order in
Theorem~\ref{intro:finite-hankel}, including its two-dimensional
optimality. We use the matrix criterion without reproving it. The
additional operator-theoretic step is to obtain these entrywise powers
as limits of orbit tests for an arbitrary invertible operator.
For the general Hankel positivity-preserver criterion, see
\cite[Proposition~4.11]{BGKP22}.

For general smooth entrywise functions, Bouthat and Guillot
\cite[Theorem~1.1]{BG26} give a fixed-dimensional criterion for preserving
positivity of real positive semidefinite matrices with entries in
$(0,\rho)$, where $\rho\in(0,\infty]$, using derivative inequalities
and an Euler--Hankel matrix; their result is
currently a preprint. Here the transform is a fixed power, and the
matrices tested are the orbit Hankel matrices of one operator.

In finite dimension, every paranormal operator is normal by
\cite[Corollary~2.14]{CR80}. In the invertible case, once the leading
$2\times2$ minor has given paranormality, two eigenvalues of different moduli yield the
powered rank-two matrix in \eqref{eq:jain-criterion} up to positive diagonal
congruence. The proof below uses approximate eigenvectors at the two extremal
spectral moduli and works without a dimension restriction.

Section~\ref{root:sec} treats the related case in which a power of the
operator is quasinormal.

\begin{proof}[Proof of Theorem~\ref{intro:finite-hankel}]
If (i) holds, then
\[
 \norm{T^nh}^{2p}=\norm h^{2p}\norm T^{2pn}\qquad(n\geq0).
\]
This is the moment sequence of
$\norm h^{2p}\delta_{\norm T^{2p}}$, so (ii) follows.
Condition (ii) implies (iii) by the definition of positive definiteness.

Assume (iii). Since $H\ne\{0\}$ and $T$ is invertible, $\norm T>0$.
Set $A=T/\norm T$ and
$D=\operatorname{diag}(\norm T^{-2pi})_{i=0}^{m-1}$.
Then
\[
 H_m(A,h;p)=D H_m(T,h;p)D\geq0\qquad(h\in H).
\]
The determinant of the leading $2\times2$ principal submatrix gives
\[
 \norm h^{2p}\norm{A^2h}^{2p}\geq\norm{Ah}^{4p},
\]
or equivalently
$\norm{Ah}^2\leq\norm h\,\norm{A^2h}$.
Thus $A$ is paranormal.  An invertible paranormal operator has a
paranormal inverse, and paranormal operators are normaloid;
see~\cite[Addendum, p.~598]{Fur67}.  Consequently, the spectral mapping
theorem for inversion gives
\[
 \max_{z\in\sigma(A)}|z|=r(A)=\norm A=1,
 \qquad
 \min_{z\in\sigma(A)}|z|
 =\frac1{r(A^{-1})}=\frac1{\norm{A^{-1}}}=:b.
\]
The spectrum is nonempty and compact, so both extrema are attained;
moreover $0<b\leq1$.

Suppose that $b<1$, and choose $\lambda,\mu\in\sigma(A)$ such that
$|\lambda|=1$ and $|\mu|=b$.
Both points belong to $\partial\sigma(A)$: the points
$(1+t)\lambda$ and $(1-t)\mu$, for $t\in(0,1)$, lie outside
$\sigma(A)$ and approach them as $t\downarrow0$.
Boundary points of the spectrum belong to the approximate point
spectrum~\cite[Chapter~VII, Proposition~6.7]{Con90}.  Choose unit vectors
$u_n,v_n$ with
\[
 (A-\lambda I)u_n\longrightarrow0,
 \qquad
 (A-\mu I)v_n\longrightarrow0.
\]

These sequences are asymptotically orthogonal. Indeed,
$0\le I-A^*A\le I$ and $\|Au_n\|\to1$ give
\[
 \|(I-A^*A)u_n\|^2\le1-\|Au_n\|^2\longrightarrow0.
\]
Using the approximate-eigenvector identities, we obtain
\[
 (1-\lambda\overline\mu)\ip{u_n}{v_n}
 =\ip{(I-A^*A)u_n}{v_n}+o(1)\longrightarrow0.
\]
Since $|\lambda\overline\mu|=b<1$, it follows that
$\ip{u_n}{v_n}\to0$.

For each fixed $k\in\Nzero$, polynomial factorization gives
$A^ku_n-\lambda^ku_n\to0$ and $A^kv_n-\mu^kv_n\to0$.
Consequently, for $h_n=u_n+v_n$,
\[
 \|A^kh_n\|^2
 =\|\lambda^ku_n+\mu^kv_n\|^2+o(1)
 \longrightarrow1+b^{2k}.
\]
Taking entrywise limits in the positive semidefinite matrices
$H_m(A,h_n;p)$ therefore gives
\[
 \bigl[(1+b^{2(i+j)})^p\bigr]_{i,j=0}^{m-1}\geq0.
\]
Apply~\eqref{eq:jain-criterion} with $x_i=b^{2i}$.
These numbers are distinct and positive.  However,
$p<\lfloor p\rfloor+1=m-2$, contrary to that criterion.
We conclude that $b=1$.

Now $\|A\|=\|A^{-1}\|=1$, so $A$ is a surjective isometry
and hence unitary. This proves (i).

To prove optimality, fix $0<s<1$ and set
$D_s=\operatorname{diag}(1,s)$ on $\C^2$ and
$q=m-1=\lfloor p\rfloor+2$.
If $h=(h_1,h_2)$ has both coordinates nonzero, then
\[
 H_q(D_s,h;p)
 =|h_1|^{2p}\bigl[(1+x_ix_j)^p\bigr]_{i,j=0}^{q-1},
 \qquad x_i=\frac{|h_2|}{|h_1|}s^{2i}.
\]
The $x_i$ are distinct and positive, and
$p>\lfloor p\rfloor=q-2$, so Jain's theorem gives positivity.
If $h_1=0$ or $h_2=0$, the displayed Hankel matrix is positive
semidefinite of rank at most one.  This includes $h=0$.
Every smaller order is positive by passage to a leading principal
submatrix.  Nevertheless, $D_s^*D_s=\operatorname{diag}(1,s^2)$ is not
a scalar multiple of the identity, so $D_s$ is not a scalar multiple
of a unitary.  No order smaller than $m$ can therefore suffice.
\end{proof}

\section{Roots of quasinormal operators}\label{root:sec}

An operator $Q\in\BH$ is \emph{quasinormal} if
$Q(Q^*Q)=(Q^*Q)Q$. We distinguish bounded roots from quasinormal
roots using Brown's representation, the similarity theorem of
Chen, Herrero, and Wu, and the Fredholm index on spectral quotients.
We then apply Proposition~\ref{prop:single} and known root-inheritance
theorems to powered orbit norms.

Pietrzycki and Stochel proved that a nonnormal quasinormal operator
with a quasinormal $n$th root, where $n\geq2$ is an integer, also has
a nonquasinormal $n$th root \cite[Theorem~6.3]{PS23}, and asked whether
the converse holds
\cite[Problem~6.4]{PS23}. Corollary~\ref{root:example} answers this
question negatively for every $n\geq2$ by an application of the
similarity theorem of Chen, Herrero, and Wu. An earlier distinction for
subnormal operators is due to Wogen \cite{Wog85}, who constructed
subnormal operators with a square root but no subnormal square root.

Write $S$ for the unilateral shift on $\ell^2(\Nzero)$, and write
$\simeq_{\mathrm u}$ for unitary equivalence. Brown's theorem
\cite[Theorem~1]{Brown53} gives the representation
\begin{equation}\label{root:brown}
 Q\simeq_{\mathrm u}N\oplus(S\otimes A),
\end{equation}
where $N$ is normal and $A$ is a bounded positive injective operator
on a Hilbert space $K$. The second summand is pure: it has no nonzero
normal reducing part. Either summand may be absent, and the unitary
equivalence classes of $N$ and $A$ are determined by $Q$.
On the pure part, $|S\otimes A|=I\otimes A$, whose restriction to
$\ker(S\otimes A)^*=e_0\otimes K$ is unitarily equivalent to $A$.

The following similarity fact treats the continuous part of $A$.
On separable spaces it is an immediate consequence of
\cite[Theorem~2.1]{CHW92}: the weights $B$ and $B^{\oplus n}$
have the same spectrum and no eigenvalues. To cover arbitrary
Hilbert-space dimension, we give a construction with uniform bounds
on the separable cyclic summands.

\begin{lemma}
\label{root:continuous}
Let $B$ be a bounded positive operator on a Hilbert space $K$, and
suppose that $B$ has no eigenvalues. For every integer $n\geq2$,
$S\otimes B$ is similar to $S\otimes(B^{\oplus n})$.
\end{lemma}
\begin{proof}
Decompose $B$ as an orthogonal sum of cyclic restrictions, and fix one
restriction $C$ on a separable space $G$. Put $D=C^{\oplus n}$ and
$F_t=E_C([0,t])$ for $t\in[0,\infty)$. Since $C$ has no eigenvalues,
$F_0=0$ and $t\mapsto F_t$ is strongly continuous. Thus the spaces
$F_tG$ form a continuous nest. Every nonzero nest interval $(F_t-F_s)G$ is infinite-dimensional,
since a finite-dimensional reducing restriction of $C$ would have an
eigenvalue. Thus $F_tG\mapsto(F_tG)^{\oplus n}$ preserves the
dimensions of all nest intervals. Davidson's similarity theorem \cite[Theorem~5.1]{Dav84}
provides an invertible operator $X:G\to G^{\oplus n}$ implementing
this correspondence and lying within distance $1/2$ of a unitary.
In particular,
\[
 \|X\|\leq\frac32,\qquad \|X^{-1}\|\leq2.
\]
These bounds are independent of the cyclic summand.

Write $F'_t=E_D([0,t])$. Since $X(F_tG)=F'_tG^{\oplus n}$,
\[
 (I-F'_t)X=(I-F'_t)X(I-F_t).
\]
For $k\in\N$ and $h\in G$, the spectral theorem and the scalar
identity $s^{2k}=\int_0^s2kt^{2k-1}\,dt$ for $s\in[0,\infty)$ give
\[
 \|D^kXh\|^2
 =\int_0^\infty2kt^{2k-1}\|(I-F'_t)Xh\|^2\,dt
 \leq\|X\|^2\|C^kh\|^2.
\]
The reverse estimate follows in the same way with $C,D$ interchanged
and $X^{-1}$ in place of $X$. Since $C^k$ and $D^k$ are injective
with dense ranges, the rule
\[
 X_k(C^kh)=D^kXh
\]
extends to an operator $X_k:G\to G^{\oplus n}$ with
$\|X_k\|\leq3/2$, bounded below by $1/2$. Its range is closed
and contains the dense range of $D^k$, so $X_k$ is invertible with
$\|X_k^{-1}\|\leq2$. Put $X_0=X$.
The identity $X_{k+1}C=DX_k$ holds first on
$\operatorname{ran}C^k$, hence everywhere by continuity. Therefore
$\bigoplus_{k\geq0}X_k$ intertwines $S\otimes C$ and
$S\otimes D$. Taking the orthogonal sum over all cyclic summands,
using the same uniform bounds, proves the assertion for $B$.
\end{proof}

\begin{proof}[Proof of Theorem~\ref{thm:intro-roots}]
For (ii), use Brown's representation and the standard power formula
\cite[proof of Theorem~6.3]{PS23}: if
$R\simeq_{\mathrm u}M\oplus(S\otimes B)$ is quasinormal, then
\begin{equation}\label{root:power}
 R^n\simeq_{\mathrm u}
 M^n\oplus\bigl(S\otimes(B^n)^{\oplus n}\bigr).
\end{equation}
Uniqueness of Brown's representation gives
$A\simeq_{\mathrm u}(B^n)^{\oplus n}$ if $R^n=Q$.
Conversely, choose a normal $n$th root $N_0$ of $N$ by bounded Borel
functional calculus. If $A\simeq_{\mathrm u}D^{\oplus n}$, formula
\eqref{root:power} shows that $N_0\oplus(S\otimes D^{1/n})$ has
$n$th power unitarily equivalent to $Q$; transporting it by that unitary
gives the required root.

For necessity in (i), suppose that $R^n=Q$ and let $E$ be the spectral
measure of $|Q|$. Representation~\eqref{root:brown} gives
$\|Q^kx\|=\||Q|^kx\|$ for $k\in\Nzero$ and $x\in H$.
Consequently, for $t\in(0,\infty)$,
\begin{equation}\label{root:growth}
 E([0,t])H
 =\bigl\{x\in H:\sup_{k\in\N}t^{-k}\|Q^kx\|<\infty\bigr\}.
\end{equation}
Indeed, the spectral theorem gives the required bound on the left.
For $x$ outside that space, some $s>t$ satisfies
$E([s,\infty))x\ne0$, and
$\|Q^kx\|\geq s^k\|E([s,\infty))x\|$ excludes the bound.
Since $R$ commutes with $Q$,
\[
 \|Q^kRx\|=\|RQ^kx\|\leq\|R\|\|Q^kx\|.
\]
Thus $E([0,t])H$ is invariant under $R$. Taking the closed span over
$0<s<t$ gives invariance of $E([0,t))H$ as well.
For the corresponding invariance statement for closed roots, see
\cite[Lemma~1]{AouUnbounded26}; the bounded case above suffices here.

Fix an eigenvalue $t$ of $A$ with finite positive multiplicity $m$.
Injectivity gives $t>0$. On the quotient
\[
 E([0,t])H/E([0,t))H\simeq L_t:=E(\{t\})H,
\]
$R$ induces a bounded operator $R_t$, represented by
$R_tx=E(\{t\})Rx$ for $x\in L_t$. Quotient formation respects
products, and both spectral subspaces reduce $Q=R^n$. Hence
$R_t^n=Q|_{L_t}=tV_t$, where $V_t$ is an isometry. Its part coming
from $N$ is unitary, while its pure part is
$S\otimes I_{\ker(A-tI)}$. Therefore $\dim\ker V_t^*=m$.

Since $R_t^n$ is bounded below, so is $R_t$. Its range contains
$\operatorname{ran}R_t^n$, whose codimension is $m$. Thus $R_t$
is Fredholm, and additivity of the index
\cite[Chapter~XI, Theorem~3.7]{Con90} gives
\[
 n\,\operatorname{ind}R_t
 =\operatorname{ind}(R_t^n)
 =\operatorname{ind}(tV_t)=-m.
\]
Since $\operatorname{ind}R_t$ is an integer, $n$ divides $m$.

Sufficiency in (i) follows from \cite[Theorem~2.1]{CHW92} in the
separable case. For arbitrary dimension, decompose
$A=A_{\rm p}\oplus A_{\rm c}$ on the
closed span of its eigenspaces and its orthogonal complement.
Split an orthonormal basis of each eigenspace into $n$ sets of equal
cardinality. The divisibility hypothesis permits this for finite
multiplicity, and infinite cardinals permit it without restriction.
Thus $A_{\rm p}\simeq_{\mathrm u}D_{\rm p}^{\oplus n}$.
Lemma~\ref{root:continuous} gives
\[
 S\otimes A_{\rm c}\ \text{similar to}\
 S\otimes(A_{\rm c}^{\oplus n}).
\]
With $D=D_{\rm p}\oplus A_{\rm c}$, it follows that $S\otimes A$
is similar to $S\otimes(D^{\oplus n})$. By \eqref{root:power},
$Q$ is similar to the $n$th power of the quasinormal operator
$N_0\oplus(S\otimes D^{1/n})$. Transporting this operator through
the similarity produces the required bounded root of $Q$.
\end{proof}

For $A=tI$, $t>0$, with no normal summand, necessity in (i) reduces
to divisibility of the defect of a unilateral shift. Keough proved
this divisibility for invertibly weighted unilateral shifts with finite
defect at least two \cite[Theorem~2.1]{Keo84}. The spectral quotient in the proof
above imposes a separate divisibility condition at each eigenvalue
of $A$.

When $K$ is separable, condition (ii) means that the spectral
multiplicity of $A$ belongs to
$\{n,2n,3n,\ldots\}\cup\{\infty\}$ almost everywhere with respect
to a maximal spectral measure. An $n$-fold orthogonal sum multiplies
each finite spectral multiplicity by $n$ and leaves infinite
multiplicity unchanged. Conversely, dividing the finite multiplicities
by $n$ constructs the spectral representation of $D$. Condition (i)
restricts only the atoms. If $A$ has an orthonormal basis of
eigenvectors, the two root-existence conditions coincide for every
order, without a separability assumption.

\begin{corollary}\label{root:example}
Let $M_t$ be multiplication by $t$ on $L^2([1,2],dt)$. The pure
quasinormal operator $Q=S\otimes M_t$ has a bounded $n$th root for
every integer $n\geq2$, but has no quasinormal root of any such order.
\end{corollary}
\begin{proof}
The weight $M_t$ has no eigenvalues and has spectral multiplicity
one. Thus \cite[Theorem~2.1]{CHW92} makes $Q$ similar to
$S\otimes M_t^{\oplus n}$, which is unitarily equivalent to
$(S\otimes M_t^{1/n})^n$. This gives a bounded $n$th root.
The multiplicity-one condition excludes quasinormal roots by
Theorem~\ref{thm:intro-roots}(ii).
\end{proof}

The next application combines Proposition~\ref{prop:single}, the
subnormal-root theorem \cite[Theorem~1.2]{PS21}, and the finite Hankel
criterion of Theorem~\ref{intro:finite-hankel}.
\begin{corollary}
\label{root:orbits}
Let $R\in\BH$, suppose that $Q=R^n$ is quasinormal for an integer
$n\geq2$, and let $p\in(0,\infty)$. Then
$(\|R^kh\|^{2p})_{k\in\Nzero}$ is positive definite for all $h\in H$
if and only if $R$ is quasinormal and either $p$ is an integer or
$\sigma(|Q|)$ contains at most one strictly positive point.
\end{corollary}
\begin{proof}
Suppose the orbit condition holds. Proposition~\ref{prop:single}
gives subnormality of $R$. The cited subnormal-root theorem then
gives quasinormality because $R^n$ is quasinormal.

For quasinormal $R$, put $B=R^*R$. Then
$R^{*k}R^k=B^k$ and $|Q|=B^{n/2}$. Thus the strictly positive
spectral points of $B$ correspond bijectively to those of $|Q|$.
Suppose $p$ is nonintegral. For real $\varepsilon>0$, let
$H_\varepsilon=E_B([\varepsilon,\infty))H$, where $E_B$ is the
spectral measure of $B$. If $H_\varepsilon\ne\{0\}$, the positive
operator $A_\varepsilon=B^{1/2}|_{H_\varepsilon}$ is invertible and
\[
 \|A_\varepsilon^kh\|^2=\langle B^kh,h\rangle=\|R^kh\|^2
 \qquad(h\in H_\varepsilon,\ k\in\Nzero).
\]
Theorem~\ref{intro:finite-hankel} therefore makes $A_\varepsilon$
a scalar multiple of the identity. If $B$ had two distinct positive
spectral points, choosing $\varepsilon$ below both would contradict
this conclusion. Hence the spectral condition is necessary.

Conversely, a quasinormal operator is subnormal. For integral $p$,
the orbit condition follows from the integer-power moment construction
in \eqref{eq:product-measure}. Under the stated spectral condition,
$B=cP$ for a positive scalar $c$ and an orthogonal projection $P$,
allowing $P=0$. For every $p\in(0,\infty)$ and $h\in H$, the positive measure
\[
 \bigl(\|h\|^{2p}-\|Ph\|^{2p}\bigr)\delta_0
 +\|Ph\|^{2p}\delta_{c^p}
\]
represents $(\|R^kh\|^{2p})_{k\geq0}$. This proves sufficiency.
\end{proof}

The recent preprint of Zhou and Yang \cite[Theorem~4.12]{ZY26}
proves that a paranormal operator with a quasinormal power is
quasinormal. It gives a finite-order version of Corollary~\ref{root:orbits}:
for $p\in(0,\infty)\setminus\N$, under the same hypotheses, the
orbit condition is equivalent to
$H_{\lfloor p\rfloor+3}(R,h;p)\geq0$ for every $h\in H$.
Indeed, the leading two-by-two minor gives paranormality, so their
theorem gives quasinormality. The restriction to $H_\varepsilon$
in the preceding proof then applies Theorem~\ref{intro:finite-hankel}
at this same order. This is the quasinormal-power counterpart of that
theorem, and also an alternative to the published subnormal-root route
in Corollary~\ref{root:orbits}.

Finally, if $R$ is any bounded $n$th root, $n\geq2$, of the operator
in Corollary~\ref{root:example}, then for every $p>0$ some vector $h$
makes $(\|R^kh\|^{2p})_{k\geq0}$ fail positive definiteness:
otherwise Corollary~\ref{root:orbits} would make $R$ quasinormal.
Moreover, \cite[Theorem~5.1]{JJPS26} gives a vector whose squared-orbit
sequence is not even conditionally positive definite.

\section{Two further limitations}\label{sec:limitations}

The distinction between integral and nonintegral exponents, and the
need to test all vectors, persist even when the product is nonzero.
The following examples distinguish these two limitations and identify
their antecedents.

For use in Example~\ref{ex:basis}, we record the following special
case of the compact-moment positivity criterion
\cite[Lemma~4.4]{CJJS21}.

\begin{lemma}\label{lem:sign}
Let $r\in(0,1)$, and let $G(z)=\sum_{n\in\Nzero}g_nz^n$ be analytic
in a disk centered at zero with radius greater than one, with
$g_n\in\R$ for every $n\in\Nzero$. The sequence
$(G(r^m))_{m\in\Nzero}$ is positive definite if and only if $g_n\geq0$
for every $n\in\Nzero$. In this case it is a Stieltjes moment sequence.
\end{lemma}

\begin{proof}
The finite signed measure $\nu=\sum_{n\geq0}g_n\delta_{r^n}$ on
$[0,1]$ has moments $G(r^m)$. The Hamburger moment theorem and the
cited criterion show that these moments are positive definite if and
only if $\nu\geq0$, or equivalently $g_n\geq0$ for all $n$.
In that case $\nu$ is also a Stieltjes representing measure.
\end{proof}

Related finite-order restrictions on the signs of signed atomic
representing measures for weighted shifts appear in
\cite[Theorem~2.3]{BCE26}.

\begin{example}\label{ex:noninteger}
The following standard obstruction follows directly from Jain's
criterion \cite[Theorem~1.1]{Jai17}. Fix
$p\in(0,\infty)\setminus\N$ and $r,\varepsilon\in(0,1)$. Let
$N=\operatorname{diag}(1,\sqrt r)$ on $\C^2$ and
$f=(1,\sqrt\varepsilon)$. For every $\kappa\in\N$, the commuting
normal tuple $(N,I,\ldots,I)$ has nonzero product, and on its first
coordinate ray,
\[
 \norm{N^nf}^{2p}=(1+\varepsilon r^n)^p
 \qquad(n\in\Nzero).
\]
Its Hankel matrix of order $m=\lfloor p\rfloor+3$ is not positive
semidefinite by \eqref{eq:jain-criterion}, applied to
$x_i=\sqrt\varepsilon\,r^i$ for $0\leq i<m$.
Thus the converse in the real-exponent part of
Theorem~\ref{thm:main} fails for every nonintegral $p>0$.
\end{example}

The square-root case also appears in
\cite[Lemma~3.3]{SS11}: if $a,b,s,t\in(0,\infty)$, then
$((as^n+bt^n)^{1/2})_{n\in\Nzero}$ is a Stieltjes moment sequence if
and only if $s=t$. The Jain criterion above gives the obstruction for every positive
nonintegral exponent, already at the level of positive definiteness.
In particular, for every integer $j\geq2$ and
$r,\varepsilon\in(0,1)$, the sequence
$((1+\varepsilon r^n)^{1/j})_{n\in\Nzero}$ is not positive definite,
although its $j$th power is represented by
$\delta_1+\varepsilon\delta_r$. Thus the orbit-norm theorem cannot be
obtained by taking roots of individual moment sequences.

Failure of basis testing already follows from
\cite[Example~3.5]{Sto91}. After multiplication by $2^{-1/2}$, the
operator in that example is the nonsubnormal contraction
\[
 T=2^{-1/2}\begin{pmatrix}1&1\\0&0\end{pmatrix},
 \qquad
 \|T^ne_i\|^{2p}=2^{-np}
 \quad(n\in\Nzero,\ i\in\{1,2\},\ p>0).
\]
Thus both basis vectors pass every positive-power moment test. This
operator is not injective. An injective weighted-shift precedent for
the integer exponent $2$ follows from \cite[Example~2.11]{Exn09}:
a subnormal weighted shift $V$ has a nonsubnormal Schur square root
$W$, and $\|W^ne_k\|^4=\|V^ne_k\|^2$ for all $n,k\in\Nzero$.
The next example supplies an explicit injective contraction for each
integer exponent $j\geq2$, with a two-coordinate vector witnessing
failure of the all-vector test.

\begin{example}\label{ex:basis}
Fix an integer $j\geq2$ and $r,\varepsilon\in(0,1)$. For
$n\in\Nzero$, set
\[
 \gamma_n=\left(\frac{1+\varepsilon r^n}{1+\varepsilon}\right)^{1/j},
 \qquad
 w_n=\sqrt{\gamma_{n+1}/\gamma_n},
\]
and let $We_n=w_ne_{n+1}$ on $\ell^2(\Nzero)$. The weights are positive,
less than one, and tend to one. Thus $W$ is an injective contraction of
norm one. For all $k,n\in\Nzero$,
\[
 \norm{W^ne_k}^{2j}
 =\frac{1+\varepsilon r^{n+k}}{1+\varepsilon r^k},
\]
a moment sequence with positive measure
$(\delta_1+\varepsilon r^k\delta_r)/(1+\varepsilon r^k)$.
Nevertheless, $W$ is not subnormal: its squared orbit sequence at
$e_0$ is $(\gamma_n)$, which is not positive definite by
Example~\ref{ex:noninteger}.

There is also an explicit vector for which the powered test fails.
Take $f=e_0+e_1$ and set
\[
 A=(1+\varepsilon)^{-1/j},\qquad
 B=(1+\varepsilon r)^{-1/j}.
\]
Orthogonality of the shifted basis vectors gives
\[
 \norm{W^nf}^{2j}=G(r^n),\qquad
 G(z)=\left[A(1+\varepsilon z)^{1/j}
       +B(1+\varepsilon rz)^{1/j}\right]^j.
\]
The function $G$ is analytic in the disk $|z|<1/\varepsilon$.
To identify its quadratic coefficient, write $a=1/j$ and expand
\[
 A(1+\varepsilon z)^a+B(1+\varepsilon rz)^a
 =A+B+a\varepsilon(A+Br)z
 +\frac{a(a-1)}2\varepsilon^2(A+Br^2)z^2+O(z^3).
\]
The coefficient of $z^2$ in $G$ is consequently
\[
 -\frac{j-1}{2j}(A+B)^{j-2}AB\varepsilon^2(1-r)^2<0.
\]
Lemma~\ref{lem:sign} proves that
$(\norm{W^nf}^{2j})_{n\geq0}$ is not positive definite.

For any $\kappa\in\N$, the commuting $\kappa$-tuple
$(W,I,\ldots,I)$ is injective componentwise and has nonzero product. It passes all the basis-vector
powered tests, with measures supported at
$(1,1,\ldots,1)$ and $(r,1,\ldots,1)$, but is not jointly subnormal.
Thus the failure of basis testing persists for injective contractions
and for commuting tuples with injective components and nonzero product.
\end{example}

\section*{Acknowledgements}

Jan Stochel thanks OpenAI for providing access to ChatGPT through the
ChatGPT for Academic Researchers program.

\section*{Declaration of generative AI and
AI-assisted technologies in the manuscript preparation process}

The authors defined the research focus, formulated the mathematical
problems, and directed the research. During manuscript preparation, they
used ChatGPT (OpenAI, [GPT-6 Astra]) iteratively to discuss candidate
proof strategies, assist with literature searches, and improve the
language and presentation. The final manuscript was written, revised,
and verified by the authors, who take full responsibility for its content.

\end{document}